\documentclass[12pt]{amsart}
\usepackage{amssymb}
\usepackage{enumerate}
\usepackage{mathtools}
\usepackage{xcolor}
\usepackage{xspace}  

\usepackage[curve,all]{xy}

\usepackage[shortlabels]{enumitem}
\setlist[1]{wide}
\setlist[2]{leftmargin=15mm}
\setlist[enumerate]{label=\rm{(\arabic*)}}
\setlist[enumerate,2]{label=\rm({\it\roman*}), }
\setlist[itemize]{label=\raisebox{0.25ex}{\tiny$\bullet$}}

\usepackage{thmtools}
\usepackage{thm-restate}
\usepackage[backref, colorlinks, linktocpage, citecolor = blue, linkcolor = blue]{hyperref}

\usepackage{cleveref}

\DeclareMathOperator{\Autz}{Aut^{\circ}}
\DeclareMathOperator{\PGL}{PGL}
\DeclareMathOperator{\GL}{GL}
\DeclareMathAlphabet{\mathpzc}{OT1}{pzc}{m}{it}
\DeclareMathAlphabet{\mathpzc}{OT1}{pzc}{m}{it}

\theoremstyle{plain}
\newtheorem{theoremA}{Theorem}

\newtheorem{propositionA}[theoremA]{Proposition}
\newtheorem{corollaryA}[theoremA]{Corollary}

\newtheorem{thm}{Theorem}[section]
\newtheorem{lem}[thm]{Lemma}
\newtheorem{prop}[thm]{Proposition} 
\newtheorem{cor}[thm]{Corollary}

\theoremstyle{definition}
\newtheorem{rem}[thm]{Remark}
\newtheorem{ex}[thm]{Example}
\newtheorem{Defn}[thm]{Definition}
\newtheorem{conjecture}[thm]{Conjecture}
\newtheorem{Algo}[thm]{Algorithm}
\usepackage{tikz,amsfonts}
\usetikzlibrary{arrows.meta,decorations.pathreplacing,positioning}

\usepackage{hyperref}

\newcommand{\I}{\textup{I}\xspace}
\newcommand{\II}{\textup{II}\xspace}
\newcommand{\III}{\textup{III}\xspace}
\newcommand{\IV}{\textup{IV}\xspace}

\newcommand{\p}{\mathbb{P}}

\newcommand{\F}{\mathbb{F}}

\newcommand{\Z}{\mathbb Z}

\newcommand{\A}{\mathbb A}

\newcommand{\Spec}{\operatorname{Spec}}
\newcommand{\GG}{\mathcal X}
\newcommand{\aaa}{\mathbf a}
\newcommand{\bbb}{\mathbf b}

\newcommand\iso{\stackrel{\simeq}{\longrightarrow}}

\newcommand{\Aut}{\operatorname{Aut}}
\newcommand{\Bir}{\operatorname{Bir}}

\newcommand{\kk}{\mathbf{k}}

\title{Birational equivalence of non-rectifiable lines} 

\author{J\'er\'emy Blanc}
\address{J\'er\'emy Blanc, Universit\'e de Neuch\^atel,
Rue Emile-Argand 11,
CH-2000 Neuch\^atel,
Switzerland}
\email{jeremy.blanc@unine.ch}

\author{Parnashree Ghosh}
\address{Parnashree Ghosh, Universit\'e de Neuch\^atel,
Rue Emile-Argand 11,
CH-2000 Neuch\^atel,
Switzerland}
\address{Department of Mathematics, Indian Institute of Science, Bengaluru 560012, India.}
\email{parnashree.ghosh@unine.ch, parnashreeg@iisc.ac.in}

\begin{document}
\begin{abstract}We study non-rectifiable lines in the affine plane, over a field of positive characteristic. We show that two such curves are birationally equivalent if and only if they are equivalent, and give the description of equivalences between two given lines.

We also provide moduli of arbitrarily
large dimension of non-rectifiable lines which are pairwise non-equivalent to each other. This implies that for each $d \geqslant 3$, there are moduli of arbitrarily
large dimension of pairwise non-isomorphic $d$-dimensional Asanuma varieties which are counterexamples to the Zariski Cancellation problem.
\end{abstract}

\maketitle
\tableofcontents

\section{Introduction}
Let $L$ be a field. We assume that all our varieties and rational maps are defined over it.

 Two closed subschemes $X,Y\subseteq \mathbb{A}^n$ are said to be \emph{equivalent} (resp.~\emph{birationally equivalent}) if there exists $\varphi\in \Aut(\A^n)=\Aut_L(\mathbb{A}^n)$ (resp.~$\varphi\in \Bir(\A^n)=\Bir_L(\mathbb{A}^n)$) such that $\varphi(X)=Y$ (resp.~$\varphi$ restricts to a birational map $X\dasharrow Y$). 

The \emph{embedding problem} \cite{SegalEtAl1971,  Abh77, KraftBourbaki,VanDenEssen2000, BVs} asks if any two closed subschemes $X,Y\subseteq \mathbb{A}^n$ isomorphic to $\mathbb{A}^m$ are always equivalent. 
It has a positive answer if 
$(m,n)=(1,2)$ and $\mathrm{char}(L)=0$ by Abhyankar-Moh-Suzuki (\cite{AM,Suzuki}, see also \cite[Theorem 2.3.5]{VanDenEssen2000}), and when
$n\ge 2m+2$ and $L$ is infinite by  Kaliman, Nori and Srinivas (\cite{Kaliman1991,Srinivas1991}), that improves a result of Jelonek \cite{Jelonek}.

It has a negative answer if $L=\mathbb{R}$ and $(m,n)=(1,3)$; the  counterexamples are given by non-trivial knots (see \cite{Shastri1992,BVs}), and for $(m,n)=(3,4)$ and $L=\mathbb{C}$  (see  \cite[Corollary 1.2]{OAI}).

If $\mathrm{char}(L)=p>0$, the embedding problem has long been known to have a negative answer for $(m,n)=(1,2)$. The first example of a family of \emph{non-rectifiable lines} (closed curves of $\A^2$ which are isomorphic to $\A^1$ but not equivalent to a coordinate line up to automorphism of $\A^2$) is given by Segre in 1957 \cite{Se} as follows:
\[
\A^1\hookrightarrow \A^2,  t \mapsto  (t^{p^2}, t+ t^{pq}),
\]
where $q\ge 2$ is not divisible by $p$. This example was probably not well-known for years. In \cite{SegalEtAl1971}  Abhyankar posed the embedding problem in the $(1,2)$ case, and then the example of Segre was rediscovered by Nagata \cite[Page 39]{Na} and often presented as the first example in many articles (see \cite[page 58]{Ganpencil} and \cite{Moh}).  Although the problem of classifying lines in the affine plane up to equivalence has been studied extensively \cite{Gan79, GanKod, Moh, Daigle1990, Daigle1995, Ganpencil, BVs}, it is still far from being completely resolved. Most of the examples available in the literature are of the following form (see Proposition~\ref{Prop:MinimalFrobenius} and Example~\ref{OldEx}).
\[
\A^1\hookrightarrow \A^2,  t \mapsto  (t^{p^e}, t+a_1t^p+a_2t^{2p}+\cdots +a_r t^{rp})\]
where $e,r\ge 2$, $rp\nmid p^e$, $p^e\nmid rp$, $a_1,\ldots,a_r\in L$, $a_r\not=0$.

The birational equivalence is much weaker if the codimension is high enough. This was first observed in \cite{Jelonek} and then strengthened by Mella and Polastri: two birational subvarieties $X,Y\subseteq \mathbb{A}^n$ of dimension $\le n-2$ are always birationally equivalent if $L$ is algebraically closed  \cite{MellaPolastri}. Therefore, a natural question is to study lines in the affine plane up to birational equivalence. In this article, we prove the following result:
\begin{theoremA}\label{Mainthm} 
Let $L$ be a field and let $C,D\subseteq \A^2_L$ be two non-rectifiable lines. If there exists $\varphi\in \mathrm{Bir}_L(\A^2)$ whose restriction is a birational map from $C$ to $D$, then $\varphi\in \mathrm{Aut}_L(\A^2)$ and $\varphi(C)=D$.
\end{theoremA}

Theorem~\ref{Mainthm} is false for rectifiable lines, as for instance $f\colon (x,y)\mapsto (x,xy)$ sends the line $y=0$ onto itself, and $f\in \mathrm{Bir}(\A^2)\setminus \mathrm{Aut}(\A^2)$. However, a line in $\A^2$ is rectifiable if and only if it is birationally equivalent to the standard line $y=0$, by \cite[Proposition 3.16]{BFH}. This result, together with Theorem~\ref{Mainthm}  gives the following:
\begin{corollaryA}\label{MainCoro}
Let $L$ be a field and let $C,D\subseteq \A^2$ be two closed subschemes isomorphic to $\A^1$. If there exists $\varphi\in \mathrm{Bir}_L(\A^2)$ whose restriction is a birational map from $C$ to $D$, then there exists $\psi\in \Aut_L(\A^2)$ such that $\psi(C)=D$.
\end{corollaryA}

To prove Theorem~\ref{Mainthm}, we will extend the scalars, work over an algebraically closed field and use birational geometry of projective surfaces, and in particular Sarkisov links. In Section~\ref{Sec:BirSark}, we give an algorithm that starts with an irreducible curve in $\p^2$ or a Hirzebruch surface $\F_n$, over an algebraically closed field, and decreases its \emph{Sarkisov degree}, to obtain a \emph{minimal pair}. We then describe the birational maps between minimal pairs. In Section~\ref{Sec:SarkiNonRec}, we apply this theory to closures of non-rectifiable lines in the affine plane and prove the following result:
\begin{propositionA}\label{Prop:Mainprop}Let $L$ be a field. 
Let $\nu,\nu^\prime\colon \A^1_L\to \A^2_L$ be two closed embeddings given by 
 \[ \nu\colon  t\mapsto (u(t),v(t)), \quad \nu^\prime\colon t\mapsto (u^\prime(t),v^\prime(t)),\text{ where}\]  $u,v,u^\prime,v^\prime\in L[t]$,  $a=\deg(u)>\deg(v)=b\ge 1,\  a^\prime=\deg(u^\prime)>\deg(v^\prime)=b^\prime\text{ and }b\nmid a, b^\prime \nmid a^\prime.$

Let $\varphi\colon \A^2 \dasharrow \A^2$ be a birational map defined over $L$, that restricts to a birational map $\Gamma\dasharrow \Gamma^{\prime}$, where $\Gamma=\nu(\A^1)$ and $\Gamma^{\prime}=\nu^{\prime}(\A^1)$. Then, $\varphi\in \Aut(\A^2)$ and is of the form
\[(x,y)\mapsto (\alpha x +P(y), \beta y+\gamma)\]
where $\alpha,\beta\in L^*$, $\gamma\in L$, $P\in L[y]$ and $\deg(P)< \frac{a}{b}$. In particular, $b^{\prime}=b$ and $a^{\prime}=a$.
\end{propositionA}
Theorem~\ref{Mainthm} and Corollary~\ref{MainCoro} then follow rather directly from Proposition~\ref{Prop:Mainprop} (see the end of Section~\ref{Sec:SarkiNonRec}). In Section~\ref{Sec:Examples} we recall the examples of non-rectifiable lines that already exist in the literature and construct some new examples not equivalent to the previous ones. We also show how Proposition~\ref{Prop:Mainprop} determines the automorphisms of $\A^2$ preserving a fixed non-rectifiable line, or its pencil of translates (see Proposition \ref{Prop:MinimalFrobenius}\ref{SegreAut}). We also use Proposition~\ref{Prop:Mainprop} to show that for each $d\ge 3$, the $d$-dimensional counterexamples
to the Zariski Cancellation Problem in positive characteristic admit moduli of
arbitrarily large dimension and the same holds for non-rectifiable
lines in $\A^2$ up to  automorphisms (Proposition~\ref{prop:family}).

\subsection{Support and AI disclosure}
The authors acknowledge support by the Swiss National Science Foundation Grant ``Del Pezzo surfaces over perfect fields'' (10003572). The second author is supported by a Swiss Government Excellence Scholarship (ESKAS), hosted by the first author. Both authors hence thank the Swiss governement for its support.

There is no AI assistance in the mathematical ideas and arguments of this paper. We have used Claude Opus 5.5 to correct typos, grammatical errors, improve exposition and to correct minor slips in some statement formulations, which didn't have any effect on the main results of the paper.

\section{Reminders on Hirzebruch surfaces and Sarkisov links}
Let us first recall some notation and classical results on Hirzebruch surfaces. We work in this section over an algebraically closed field $\kk$. 
\begin{Defn}\label{Def:Fn}
Let $n\ge 0$. We define the {\bf Hirzebruch surface $\mathbb{F}_n$} to be the quotient of $(\A^2\setminus \{0\})^2$ by the action of $(\mathbb{G}_m)^2$, by 
\[ \begin{array}{ccc}
(\mathbb{G}_m)^2 \times (\A^2\setminus \{0\})^2 & \longrightarrow & (\A^2\setminus \{0\})^2\\
(\lambda,\mu), (x_0,x_1,y_0,y_1) &\mapsto& (\lambda^{-n}\mu x_0,\mu x_1,\lambda y_0,\lambda y_1)\end{array}\]
and denote by $[x_0:x_1;y_0:y_1]$ the class of $(x_0,x_1,y_0,y_1)$. 

We obtain a morphism $\pi_n\colon \mathbb{F}_n\to \mathbb{P}^1$, $[x_0:x_1;y_0:y_1]\mapsto [y_0:y_1]$, that is a $\mathbb{P}^1$-bundle and identifies $\mathbb{F}_n$ with $\mathbb{P}(\mathcal{O}_{\mathbb{P}^1}\oplus \mathcal{O}_{\mathbb{P}^1}(n))$.

We denote by $s_n\subseteq \mathbb{F}_n$ the section given by $x_0=0$ and $f_n$ the fibre $y_0=0$.
\end{Defn}

\begin{lem}\label{Lem:Fnintersection}Let $n\ge 0$. We have $\mathbb{F}_n \setminus (s_n \cup f_n)\simeq \A^2$ and $\mathrm{Pic}(\mathbb{F}_n)= \mathbb{Z} s_n\bigoplus \mathbb{Z} f_n$. Moreover,
\[ s_n \cdot f_n=1, \quad f_n^2=0, \quad s_n^2=-n.\]
\end{lem}
\begin{proof}
The map $(x,y)\mapsto [1:x;1:y]$ is an isomorphism $\A^2 \to \mathbb{F}_n \setminus (s_n \cup f_n)$. As $\mathrm{Pic}(\A^2)$ is trivial, this shows that $s_n$ and $f_n$ generate $\mathrm{Pic}(\mathbb{F}_n)$.

As $f_n$ is a fibre of the $\mathbb{P}^1$-bundle $\pi_n\colon \mathbb{F}_n\to \mathbb{P}^1$, we have $f_n^2=0$.

Moreover, $(x,y)\mapsto [x:1;y:1]$ is another open embedding $\A^2 \hookrightarrow \mathbb{F}_n$. In this chart, $s_n$ and $f_n$ are $x=0$ and $y=0$ respectively. This proves that $s_n\cdot f_n=1$.

Denote by $s^{+}\subset \mathbb{F}_n$ the section $x_1=0$. Since $\frac{x_1}{x_0y_0^n}$ is a rational function on $\mathbb{F}_n$, we obtain $s^{+}\sim s_n+nf_n$. Moreover, $s^{+}$ is disjoint from $s_n$, so $0=s_n\cdot s_{+}=s_n^2+n s_nf_n=s_n^2+n$, which gives $s_n^2=-n$.

We have proven the equalities $s_n \cdot f_n=1, f_n^2=0, s_n^2=-n$. The intersection form on $\mathbb{Z} s_n\bigoplus \mathbb{Z} f_n$ is then non-degenerate, which proves that $\mathrm{Pic}(\mathbb{F}_n)= \mathbb{Z} s_n\bigoplus \mathbb{Z} f_n$.
\end{proof}
\begin{lem}\label{lem:KFn}
The canonical divisor of $\mathbb{F}_n$ is given by \[K_{\mathbb{F}_n}= -2s_n-(n+2)f_n.\]
\end{lem}
\begin{proof}
We consider the two open embeddings 
$\mathbb{A}^2 \hookrightarrow \mathbb{F}_n$ given by
\[(x,y)\mapsto [1:x;1:y], \quad (u,v)\mapsto [u:1;v:1] \]
and take the differential form $dx\wedge dy$ on the first chart. If $uv\not=0$, we have $[u:1;v:1]=[1:\frac{1}{uv^n};1:\frac{1}{v}]$, so the glueing function gives $x=\frac{1}{uv^n}$ and $y=\frac{1}{v}$, so $dx\wedge dy= \frac{1}{u^2v^{n+2}} du\wedge dv$, which gives the result.
\end{proof}
\begin{lem}\label{Lem:F1P2} 
For each  point $p\in  \mathbb{P}^2$, there is a birational morphism $\mathbb{F}_1\to \mathbb{P}^2$ that is the blow-up of $p$. It sends the fibres of $\pi_1\colon \mathbb{F}_1\to \mathbb{P}^1$ to the lines through $p$.

For each such morphism and each closed curve $C\subseteq \mathbb{P}^2$, the strict transform on $ \mathbb{F}_1$ is a curve $\tilde{C}$ which satisfies 
\[ \tilde{C}\cdot s_1=m_p(C), \quad \tilde{C}\cdot f_1=\deg(C)-m_p(C).\]
\end{lem}
\begin{proof}Applying an automorphism of $\mathbb{P}^2$, we may assume that $p=[1:0:0]$.

The morphism $\eta\colon\mathbb{F}_1\to \mathbb{P}^2$, $[x_0:x_1;y_0:y_1]\to [x_1:x_0y_0:x_0y_1]$ is the blow-up of $[1:0:0]$. To show that, we first observe that the surface $\mathbb{P}^2$ is the union of three open subsets isomorphic to $\A^2$, via 
\[(x,y)\mapsto [1:x:y], \ \ (x,y)\mapsto [x:1:y], \ \ (x,y)\mapsto [x:y:1].\]
Similarly, $\mathbb{F}_1$ is the union of four open subsets isomorphic to $\A^2$, via
\[ (x,y)\mapsto [x:1;y:1],\ \  (x,y)\mapsto [1:x;y:1], \ \ (x,y)\mapsto [x:1;1:y],\ \  (x,y)\mapsto [1:x;1:y].\]
Applying $\eta$ we obtain morphisms $\A^2\to \mathbb{P}^2$.
\[ (x,y)\mapsto [1:xy:x],\ \  (x,y)\mapsto [x:y:1], \ \ (x,y)\mapsto [1:x:xy],\ \  (x,y)\mapsto [x:1:y].\]
The second and fourth correspond to the third and second chart of $\mathbb{P}^2$ and the first and third correspond to the blow-up of the first chart of $\mathbb{P}^2$ at the origin.

We now take a closed curve $C\subseteq \mathbb{P}^2$. Let us denote by $L\subseteq \mathbb{P}^2$ the line where the second homogeneous coordinate vanishes.  As $s_1=\eta^{-1}(p)$ is the exceptional curve, we obtain $\eta^*(C)=\tilde{C}+m_p(C)s_1$ and $\eta^*(L)=\tilde{L}+s_1$ and $\tilde{L}=f_1$. We calculate $s_1\cdot \eta^*(L)=s_1\cdot (s_1+f_1)\stackrel{\text{Lemma~\ref{Lem:Fnintersection}}}{=}0$. As $C\sim \deg(C)\cdot L$, we have $s_1\cdot \eta^*(C)=0$. This gives $0=s_1\cdot (\tilde{C}+m_p(C)s_1)$, so $s_1\cdot \tilde{C}=m_p(C)$. We also have
 $\deg(C)=C\cdot L=\eta^*(L)\cdot \eta^*(C)=(f_1+s_1)\cdot (\tilde{C}+m_p(C)s_1)\stackrel{\text{Lemma~\ref{Lem:Fnintersection}}}{=}(f_1+s_1)\cdot \tilde{C}=f_1\cdot \tilde{C}+m_p(C)$, which yields $\tilde{C}\cdot f_1=\deg(C)-m_p(C)$.
\end{proof}

\begin{ex}\label{Exa:PGL2PGL2F0}
The group $\mathrm{PGL}_2 \times \mathrm{PGL}_2$ acts on $\mathbb{F}_0=\mathbb{P}^1\times \mathbb{P}^1$ by 
\[ \begin{array}{ccc}
\mathrm{PGL}_2 \times \mathrm{PGL}_2 \times \mathbb{F}_0 & \longrightarrow &\mathbb{F}_0\\
(\begin{bsmallmatrix} \alpha & \beta \\ \gamma & \delta \end{bsmallmatrix}, \begin{bsmallmatrix} a & b \\ c & d \end{bsmallmatrix} , [x_0:x_1;y_0:y_1])&\mapsto& [\alpha x_0+ \beta x_1:\gamma x_0+\delta x_1; a y_0+by_1:c y_0+dy_1]\end{array}\]
This action is transitive on $\mathbb{F}_0$, and gives an isomorphism $\Autz(\mathbb{F}_0)\simeq \PGL_2\times \PGL_2$. Moreover, $\Aut(\mathbb{F}_0)=\Autz(\mathbb{F}_0)\rtimes \langle \tau\rangle$, where $\tau\colon [x_0:x_1;y_0:y_1]\mapsto [y_0:y_1;x_0:x_1]$.
\end{ex}
\begin{ex}\label{Exa:GL2knFn}
Let $n\ge 1$. We denote by $\kk[y_0,y_1]_n$ the vector space of homogeneous polynomials of degree $n$ in $y_0,y_1$. The group $\mathrm{GL}_2 \ltimes \kk[y_0,y_1]_n$ acts on $\mathbb{F}_n$, via 
\[ \begin{array}{ccc}
\mathrm{GL}_2 \ltimes \kk[y_0,y_1]_n \times \mathbb{F}_n & \longrightarrow &\mathbb{F}_n\\
(\begin{psmallmatrix} a & b \\ c & d \end{psmallmatrix}, P , [x_0:x_1;y_0:y_1])&\mapsto& [x_0:x_1+P(y_0,y_1)x_0; a y_0+by_1:c y_0+dy_1]\end{array}\]
There are two orbits under this action: the curve $s_n$ and its complement. We moreover obtain an isomorphism $\Aut(\mathbb{F}_n)=\Autz(\mathbb{F}_n)=(\GL_2 \ltimes \kk[y_0,y_1]_n) /\mu_n$, where $\mu_n=\{\alpha\in \kk^*\mid \alpha^n=1\}$.
\end{ex}
\begin{lem}\label{lem:FnFnplus1simple}
Let $n\ge 0$, the birational map
\[ \begin{array}{cccc}
\varphi\colon& \mathbb{F}_n & \dasharrow &\mathbb{F}_{n+1}\\
& [x_0:x_1;y_0:y_1]&\mapsto& [x_0:x_1y_0;y_0:y_1]\end{array}\]
is given by the blow-up of $[0:1;0:1]$, followed by contracting the strict transform of the curve~$f_n$. 

Its inverse $\varphi^{-1}$ is given by the blow-up of $[1:0;0:1]$, followed by contracting the strict transform of the curve $f_{n+1}$.
\end{lem}
\begin{proof}
Let $\tau\colon X\to \mathbb{F}_n$ and $\tau'\colon X^{\prime}\to \mathbb{F}_{n+1}$ be the blow-ups of $p=[0:1;0:1]\in \mathbb{F}_n$ and $q=[1:0;0:1]\in \mathbb{F}_{n+1}$, and let $E=\tau^{-1}(p)\subseteq X$, $E'=\tau'^{-1}(q)\subseteq X^{\prime}$ be the exceptional curves. We now prove that $\kappa=\tau'^{-1}\circ \varphi\circ \tau$ is an isomorphism $X \iso X^{\prime}$, that sends $E$ onto the strict transform of $f_{n+1}$ and sends the strict transform of $f_n$ onto $E'$. This will prove the result.

The surface $\mathbb{F}_n$ is the union of four open subsets isomorphic to $\A^2$, given by 
\[ (x,y)\mapsto [x:1;y:1],\ \  (x,y)\mapsto [1:x;y:1], \ \ (x,y)\mapsto [x:1;1:y],\ \  (x,y)\mapsto [1:x;1:y].\]
The point $[0:1;0:1]$ only appears in the first chart and corresponds to the origin of $\A^2$. The blow-up of $\A^2$ at this point is the union of two open subsets isomorphic to $\A^2$, so we obtain five charts on $X$, whose composition with $\tau$ send $(x,y)\in \A^2$ onto
\[ [xy:1;y:1],\ \ [x:1;xy:1],\ \ [1:x;y:1], \ \ [x:1;1:y],\ \  [1:x;1:y]\in \mathbb{F}_{n}.\]
Applying $\varphi$ to each of these gives respectively
\[ [x:1;y:1],\ \ [1:y;xy:1],\ \ [1:xy;y:1], \ \ [x:1;1:y],\ \  [1:x;1:y]\in \mathbb{F}_{n+1}.\]
These are the charts on $X^{\prime}$, as this one is obtained by blowing-up the origin in the chart $(x,y)\mapsto [1:x;y:1]$.

Moreover, $E\subseteq X$ is the curve given by $y=0$ in the first chart and $x=0$ on the second, and thus corresponds to the strict transform of $f_{n+1}\subseteq \mathbb{F}_{n+1}$.

Similarly, $E'\subseteq X^{\prime}$ is the curve given by $y=0$ in the second and third chart, and thus corresponds to the strict transform of $f_{n}\subseteq \mathbb{F}_{n}$.
\end{proof}
\begin{lem}\label{Lem:Sarkisovlink}
Let $n\ge 0$ and let $p\in \mathbb{F}_n$ be a point. The blow-up of $p$, followed by the contraction of the strict transform of the fibre $f_p=\pi_n^{-1}(\pi_n(p))$ through $p$ gives a birational map $\psi\colon \mathbb{F}_n \dasharrow \mathbb{F}_{m}$ such that $\pi_m\psi=\pi_n$ and such that $m=n-1$ if $n\ge 1$ and $p\not\in s_n$ and $m=n+1$ otherwise.
\end{lem}
\begin{proof}
If $p=[0:1;0:1]$, the result follows by applying Lemma~\ref{lem:FnFnplus1simple} and choosing $\psi=\varphi$, $m=n+1$.

More generally, if $n=0$ or if $p\in s_n$, there exist $\hat\alpha\in\Aut(\mathbb{F}_n)$ and $\alpha\in \Aut(\mathbb{P}^1)$  such that $\hat\alpha(p)=[0:1;0:1]$ and $\alpha\pi_n=\pi_n\hat\alpha$ (see Example~\ref{Exa:PGL2PGL2F0} when $n=0$ and Example~\ref{Exa:GL2knFn} when $n\ge 1$). In that case, we have $m=n+1$, we choose $\hat\alpha'\in\Aut(\mathbb{F}_{m})$ with $\alpha^{-1}\pi_{m}=\pi_{m}\hat\alpha'$ (which exists by Example~\ref{Exa:GL2knFn}) and choose $\psi=\hat\alpha'\varphi\hat\alpha\colon \mathbb{F}_n\dasharrow \mathbb{F}_{m}$, which satisfies  $\pi_m\psi=\pi_n$.

If $n\ge 1$ and $p\in \mathbb{F}_n\setminus s_n$, there exist $\hat\alpha\in\Aut(\mathbb{F}_n)$ and $\alpha\in \Aut(\mathbb{P}^1)$  such that $\hat\alpha(p)=[1:0;0:1]$ and $\alpha\pi_n=\pi_n\hat\alpha$ (the existence follows from Example~\ref{Exa:GL2knFn}). In that case, we have $m=n-1$, we choose $\hat\alpha'\in\Aut(\mathbb{F}_{m})$ with $\alpha^{-1}\pi_{m}=\pi_{m}\hat\alpha'$ (whose existence follows from Example~\ref{Exa:PGL2PGL2F0} if $m=0$ and from Example~\ref{Exa:GL2knFn} if $m\ge 1$) and choose $\psi=\hat\alpha'\varphi^{-1}\hat\alpha\colon \mathbb{F}_n\dasharrow \mathbb{F}_{m}$, where $\varphi$ is as in Lemma~\ref{lem:FnFnplus1simple}, which satisfies  $\pi_m\psi=\pi_n$.
\end{proof}

\begin{Defn} \label{def:Type14}
A birational morphism $\mathbb{F}_1\to \mathbb{P}^2$ as in Lemma~$\ref{Lem:F1P2}$, blow-up at $p\in \mathbb{P}^2$ is called a {\bf Sarkisov link of type $\mathrm{III}$}. 
Its inverse $\mathbb{P}^2\dasharrow \mathbb{F}_1$ is
called a {\bf Sarkisov link of type $\mathrm{I}$ centred at $p\in \mathbb{P}^2$}.

A birational map $\psi\colon \mathbb{F}_n\dasharrow \mathbb{F}_m$, that is the blow-up of a point $p\in \mathbb{F}_n$, followed by the contraction of the strict transform of fibre $f_p=\pi_n^{-1}(\pi_n(p))$ and such that $\pi_m\psi=\alpha\pi_n$ for some $\alpha\in \Aut(\mathbb{P}^1)$ $($see for instance Lemma~$\ref{Lem:Sarkisovlink})$ is called a {\bf Sarkisov link of type $\mathrm{II}$ centred at $p\in \mathbb{F}_n$}.

An automorphism of $\mathbb{F}_0=\mathbb{P}^1\times \mathbb{P}^1$ that exchanges the two factors $($i.e.~an element of the form $[x_0:x_1;y_0:y_1]\mapsto [ a y_0+by_1:c y_0+dy_1;\alpha x_0+ \beta x_1:\gamma x_0+\delta x_1]$ for some $\begin{bsmallmatrix} \alpha & \beta \\ \gamma & \delta \end{bsmallmatrix}, \begin{bsmallmatrix} a & b \\ c & d \end{bsmallmatrix}\in \mathrm{PGL}_2)$  is called a {\bf Sarkisov link of type $\mathrm{IV}$}.
\end{Defn}
\begin{rem}Note that the inverse of a Sarkisov link is a Sarkisov link. Moreover, if $\varphi\colon X\dasharrow Y$ is a Sarkisov link and $\alpha\in\Autz(X)$, $\beta\in \Autz(Y)$, then $\beta\varphi\alpha$ is again a Sarkisov link $X\dasharrow Y$.
\end{rem}
\begin{thm}[\cite{Corti,Iskovskikh}]\label{thm:factorisation}
Let $X,Y$ be two surfaces, each of them equal to either $\mathbb{P}^2$ or some Hirzebruch surface $\mathbb{F}_n$, with $n\ge 0$ $(X$ and $Y$ do not need to be the same$)$. Every birational map $X\dasharrow Y$ is either an isomorphism or is a composition of Sarkisov links of type $\mathrm{I}$, $\mathrm{II}$, $\mathrm{III}$ or $\mathrm{IV}$, as in Definition~$\ref{def:Type14}$.
\end{thm}

\section{Birational maps between Sarkisov pairs}
\label{Sec:BirSark}
We consider closed irreducible curves contained in the projective plane or a Hirzebruch surface. The proof of Theorem~\ref{thm:factorisation} made by Corti and Iskovskikh takes a homaloidal linear system and decreases its Sarkisov degree, until reaching a homaloidal system of curves of low degree without any singularities, which corresponds to an isomorphism.

We will define a similar algorithm for closed curves instead of homaloidal linear systems. In that case, the algorithm will stop with curves that may still have singularities, but rather with small multiplicity in comparison with the degree. These will be called minimal pairs, because they minimise the Sarkisov degree that we will define. They will not be unique, contrary to the case of homaloidal systems, but we will describe the Sarkisov links between minimal pairs. In this section we work over an algebraically closed field.

\subsection{Sarkisov pairs}
\begin{Defn}\label{Defn:minimalpair}
A {\bf Sarkisov pair} $(C,X)$ is a closed irreducible curve $C\subseteq X$, where $X$ is either $\mathbb{P}^2$ or some Hirzebruch surface $\mathbb{F}_n$, with $n\ge 0$. We associate to it a couple $(d,M)$, called the {\bf Sarkisov degree of $(C,X)$.}
\begin{enumerate}
    \item The number $d$ is defined to be $\frac{\deg(C)}{3}$ if $X=\mathbb{P}^2$ and to be  $\frac{C\cdot f_n}{2}$ if $X=\mathbb{F}_n$.
    
    \item The multiplicity $M$ is a sequence of integers $m_1\ge \cdots \ge m_r\ge 2$, corresponding to the multiplicities of all singular points in a resolution of singularities of $C$ (we thus include infinitely near points).
\end{enumerate}
We order the Sarkisov degrees $(d,M)$ by taking the lexicographic order. For instance, an initial segment is smaller: $(m_1 \ge m_2 \ge \cdots \ge m_r) < (m_1 \ge m_2 \ge \cdots\ge m_r \ge m_{r+1})$. This gives a total ordering on Sarkisov degrees. 
\end{Defn}

\begin{rem}\label{Rem:DCC}
In the above definition, note that $d\in \frac{1}{2}\mathbb{N}\cup \frac{1}{3}\mathbb{N}$, and all multiplicities $m_i$ are positive integers. The set of possible Sarkisov degrees has then the descending chain condition $($DCC$)$. The smallest element is $(0,\varnothing)$, which is the Sarkisov degree of a fibre in a Hirzebruch surface.
\end{rem}

\begin{Defn}
Let $(C,X)$ and $(C^{\prime},X^{\prime})$ be two Sarkisov pairs. A {\bf birational map of pairs} $\varphi\colon (C,X)\dasharrow (C^{\prime},X^{\prime})$ is a birational map $\varphi\colon X\dasharrow X^{\prime}$ whose restriction gives a birational map $C\dasharrow C^{\prime}$.
\end{Defn}

\begin{lem}\label{lem:Sarkisovdecrease}
    Let $(C,X)$ and $(C^{\prime},X^{\prime})$ be two Sarkisov pairs, with Sarkisov degrees $(d,M)$ and $(d^{\prime},M^{\prime})$ respectively. Let $\varphi\colon (C,X)\dasharrow (C^{\prime},X^{\prime})$ be a Sarkisov link. Then, we have:
\begin{enumerate}[\upshape (I)]
    \item \label{IneqTypeI}
    If $\varphi$ is of type $\mathrm{I}$, centred at $p\in X$, $($here $X=\mathbb{P}^2)$, then $d^{\prime}-d=\frac{1}{2}(d-m_p(C))$ and
    \[\begin{array}{rcl}
    (d,M)> (d^{\prime},M^{\prime}) &\Leftrightarrow& m_p(C)> d \text{ or } m_p(C)=d>1;\\
    (d,M)=(d^{\prime},M^{\prime})&\Leftrightarrow& m_p(C)=d=1\ (\text{so $C$ is a cubic of $\mathbb{P}^2$, smooth at $p$});\\
    (d,M)< (d^{\prime},M^{\prime})& \Leftrightarrow& m_p(C)<d.\end{array}\]
    \item \label{IneqTypeII}
    If $\varphi$ is of type $\mathrm{II}$, centred at $p\in X$, $($here $X=\mathbb{F}_n)$, then $d^{\prime}=d\in \frac{1}{2}\mathbb{N}$ and $C'\cdot (K_{X'})=C\cdot (K_X)+2(m_p(C)-d)$. Moreover, the following hold:
    \begin{enumerate}
    \item
     If $d\in \{0,\frac{1}{2}\}$, then $(d,M)=(d^{\prime},M^{\prime})=(0,\emptyset)$ or $(d,M)=(d^{\prime},M^{\prime})=(\frac{1}{2},\emptyset)$.
     \item
      If $d\ge 1$, then 
    \[\begin{array}{rcl}
    (d,M)> (d^{\prime},M^{\prime}) &\Leftrightarrow& m_p(C)>d; \\
    (d,M)=(d^{\prime},M^{\prime})&\Leftrightarrow& m_p(C)=d;\\
    (d,M)< (d^{\prime},M^{\prime})& \Leftrightarrow& m_p(C)<d.\end{array}\]
      \end{enumerate} 
    \item \label{IneqTypeIII}
    If $\varphi$ is of type $\mathrm{III}$, then $d^{\prime}=\frac{2d+C\cdot s_1}{3}$ and
    \[\begin{array}{rcl}
    (d,M)> (d^{\prime},M^{\prime}) &\Leftrightarrow& C\cdot s_1< d; \\
    (d,M)=(d^{\prime},M^{\prime})&\Leftrightarrow& C\cdot s_1=d=1;\\
    (d,M)< (d^{\prime},M^{\prime})& \Leftrightarrow& C\cdot s_1> d \text{ or }C\cdot s_1=d\ge 2.\end{array}\]
    \item \label{IneqTypeIV}
    If $\varphi$ is of type $\mathrm{IV}$, then 
    \[\begin{array}{rcl}
    (d,M)> (d^{\prime},M^{\prime}) &\Leftrightarrow& C\cdot f_0>C\cdot s_0; \\
    (d,M)=(d^{\prime},M^{\prime})&\Leftrightarrow& C\cdot f_0=C\cdot s_0;\\
    (d,M)< (d^{\prime},M^{\prime})& \Leftrightarrow& C\cdot f_0<C\cdot s_0.\end{array}\]
\end{enumerate}

\end{lem}
\begin{proof}
\ref{IneqTypeI}: Suppose first that $\varphi$ is of type $\mathrm{I}$, which implies that $X=\mathbb{P}^2$ and $X^{\prime}=\mathbb{F}_1$.
By Lemma~\ref{Lem:F1P2}, we have $\tilde{C}\cdot f_1=\deg(C)-m_p(C)$, so $d^{\prime}=\frac{\deg(C)-m_p(C)}{2}$. Moreover, $d=\frac{\deg(C)}{3}$, so $d^{\prime}-d=\frac{\deg(C)}{6}-\frac{m_p(C)}{2}=\frac{1}{2}(d-m_p(C))$. If $m_p(C)>d$, we have $d^{\prime}<d$ and thus $(d,M)>(d^{\prime},M^{\prime})$. If $m_p(C)<d$, we have $d^{\prime}>d$ and thus $(d,M)<(d^{\prime},M^{\prime})$. If $m_p(C)=d$, then $d=d^{\prime}$. If $m_p(C)=1$, then $M=M^{\prime}$, so $(d,M)=(d^{\prime},M^{\prime})$. If $m_p(C)>1$, then $M^{\prime}$ is obtained from $M$ by deleting one occurrence of $m_p(C)$. As the multiplicities are listed in non-increasing order, it follows that $M'<M$. Therefore $(d,M)>(d^{\prime},M^{\prime})$. This gives Case~\ref{IneqTypeI}.

\ref{IneqTypeII}: Let $\pi_n\colon \F_n\to \mathbb{P}^1$ be the $\mathbb{P}^1$-bundle defined in Definition \ref{Def:Fn} and $f_p=\pi_n^{-1}(\pi_n(p))\subseteq X=\mathbb{F}_n$ be the fibre over $p$. Let $\eta\colon Y\to X=\mathbb{F}_n$ be the blow-up of $p$, and let $E=\eta^{-1}(p)$ be the exceptional curve. Then, $\nu=\varphi\circ \eta$ is a birational morphism $Y \to X^{\prime}=\mathbb{F}_m$, where $m=n\pm 1$, with exceptional curve $\tilde{f_p}$, the strict transform of $f_p$ (see Lemma~\ref{lem:FnFnplus1simple}).  This gives the following diagram
\begin{center}
\begin{tikzpicture}[
    line/.style={gray, line width=1.5pt},
    arrow/.style={black, line width=1.2pt, -{Stealth[length=3mm]}},
    dot/.style={circle, fill=black, inner sep=1.5pt}
]

\draw[line] (2.5,4) -- (3.5,6);
\node at (2.9,5.5) {$\tilde{f_p}$};

\draw[line] (2.5,5) -- (3.5,3);
\node at (3.3,4) {$E$};

\draw[arrow] (3.2,5.1) -- (4.8,5.65);
\node at (4,5.65) {$\nu$};

\draw[arrow] (3,3.7) -- (1.2,3.4);
\node at (2.1,3.8) {$\eta$};

\draw[line] (1,6) -- (1,3);
\node[dot] at (1,3.4) {};
\node at (0.7,4.5) {$f_p$};
\node at (0.7,3.4) {$p$};

\draw[line] (5,6) -- (5,3);
\node[dot] at (5,5.7) {};
\node at (5.25,5.7) {$q$};
\node at (5.25,4.5) {$f_q$};

\end{tikzpicture}\end{center}

Then, $E$ is the strict transform of the fibre $f_q\subseteq X^{\prime}$ over $q$. We moreover obtain 
$\eta^{*}(f_p)=\tilde{f_p}+E=\nu^*(f_q)$. We now write $\tilde{C}\subseteq Y$ the strict transform of $C\subseteq X$, that is also the strict transform of $C^{\prime}\subseteq X^{\prime}$. We get $\eta^*(C)=\tilde{C}+m_p(C)\cdot E$, and thus $\tilde{C}\cdot E=m_p(C)$, as $\eta^*(C)\cdot E=0$. We also have $2d=C\cdot f_p=\eta^*(C)\cdot \eta^*(f_p)=\tilde{C}\cdot (\tilde{f}_p+E)=m_q(C^{\prime})+m_p(C)$ and $2d^{\prime}=C^{\prime}\cdot f_q=\nu^*(C^{\prime})\cdot \nu^*(f_q)=\tilde{C}\cdot \nu^*(f_q)=2d$. Hence, $d=d^{\prime}$, and $M^{\prime}$ is obtained from $M$ by removing one occurrence of $m_p(C)$  and inserting $m_{q}(C^{\prime})=2d-m_p(C)$, unless one of these is $\le 1$.

If $d=0$, both curves are fibres of $\pi_n$ and $\pi_m$ respectively, and are smooth, so $(d,M)=(d^{\prime},M^{\prime})=(0,\emptyset)$.

If $d=\frac{1}{2}$, both curves are sections of $\pi_n$ and $\pi_m$ respectively, and are smooth, so $(d,M)=(d^{\prime},M^{\prime})=(\frac{1}{2},\emptyset)$. 

Assume now that $d\ge 1$. If $m_p(C)= d$, then $m_p(C)=m_q(C^{\prime})$, so $(d,M)=(d^{\prime},M^{\prime})$. If $m_p(C)>d$, then $m_q(C^{\prime})=2d-m_p(C)<m_p(C)$. As $m_p(C)+m_q(C^{\prime})=2d\ge 2$, we find $m_p(C)\ge 2$, so $M'$ is obtained from $M$ by either deleting one occurrence of $m_p(C)$ if $m_q(C')\le 1$ or deleting $m_p(C)$ and inserting $m_q(C')$ if $m_q(C') \ge 2$. Therefore  
$(d,M)>(d^{\prime},M^{\prime})$ as $m_q(C')<m_p(C)$. The case $m_p(C)<d$ is similar: we obtain $m_q(C^{\prime})>m_p(C)$ and $(d^{\prime},M^{\prime})>(d,M)$.

It remains to prove the equality $C'\cdot (K_{X'})=C\cdot (K_X)+2(m_p(C)-d)$. By the ramification formula we have
\[K_Y=\eta^*(K_X)+E=\nu^*(K_{X'})+\tilde{f}_p.\]
This gives
$\tilde{C}\cdot K_Y=(\eta^*(C)-m_p(C)\cdot E)\cdot (\eta^*(K_X)+E)=C\cdot K_X+m_p(C)$, and similarly $\tilde{C}\cdot K_Y=C'\cdot K_{X'}+m_{q}(C')$. Hence, $C\cdot K_X+m_p(C)=C'\cdot K_{X'}+m_{q}(C')$, that means $C\cdot K_X=C'\cdot K_{X'}+2(d-m_p(C))$ giving the desired equality.

\ref{IneqTypeIII}: Suppose first that $\varphi$ is of type $\mathrm{III}$, which implies that $X=\mathbb{F}_1$ and $X^{\prime}=\mathbb{P}^2$. Denote by $q=\varphi(s_1)$ the point where $s_1$ is contracted, and write $m=s_1\cdot C$. Lemma~\ref{Lem:F1P2} gives $m_{q}(C^{\prime})=m$ and $C\cdot f_1=\deg(C^{\prime})-m_q(C^{\prime})$, so $\deg(C^{\prime})=C\cdot f_1+m$. We find $d^{\prime}=\frac{\deg(C^{\prime})}{3}=\frac{2d+m}{3}$. This gives $d^{\prime}-d=\frac{m-d}{3}$.  If $m<d$, then $d^{\prime}<d$ so $(d^{\prime},M^{\prime})<(d,M)$. If $m>d$, then $d^{\prime}>d$ so $(d^{\prime},M^{\prime})>(d,M)$. If $m=d$, then $d^{\prime}=d$. Moreover, $M^{\prime}$ is obtained from $M$ by adding one occurrence of $m$ and arranging the entries in non-increasing order, unless $m=1$. We then find $(d^{\prime},M^{\prime})=(d,M)$ if $m=1$ and $(d^{\prime},M^{\prime})>(d,M)$ if $m\ge 2$.

\ref{IneqTypeIV}: Here we exchange the two factors of $X=\mathbb{F}_0=\mathbb{P}^1\times \mathbb{P}^1$. This exchanges $s_0$ and $f_0$, and thus gives $d=\frac{C\cdot f_0}{2}$, $d^{\prime}=\frac{C\cdot s_0}{2}$, and $M=M^{\prime}$.
\end{proof}
\subsection{Peak reduction}
\begin{Defn}\label{Defi:Peak}
    Let $(C,X)$ and $(C^\prime,X^\prime)$ be Sarkisov pairs, and let $\varphi\colon (C,X)\dasharrow (C^\prime,X^\prime)$ be a birational map of pairs, that we decompose as 
    \[ \varphi=\varphi_r\varphi_{r-1}\cdots \varphi_1,\]
    where  $\varphi_i\colon (C_{i-1},X_{i-1})\dasharrow (C_i,X_i)$ is a Sarkisov link for each $i\in \{1,\ldots,r\}$, with $(C_0,X_0)=(C,X)$, $(C_r,X_r)=(C^{\prime},X^{\prime})$, and let us denote by $(d_i,M_i)$ the Sarkisov degree of $(C_i,X_i)$ for each $i\in \{0,\ldots,r\}$.

    For each $i\in \{1,\ldots,r-1\}$, we say that the decomposition has a \emph{peak at $(C_i,X_i)$} if  $(d_i,M_i)\ge (d_{i-1},M_{i-1})$ and $(d_i,M_i)\ge (d_{i+1},M_{i+1}),$ with one of the two inequalities being strict. If this holds, we say a peak is \emph{small} if $d_i\le \frac{1}{2}$ otherwise we say it is large.
\end{Defn}
\begin{rem}\label{Rem:Smallpeak}Let us take the notation of Definition~\ref{Defi:Peak} and assume that a small peak occurs at $(C_i,X_i)$. As $d\in \frac{1}{2}\mathbb{N}\cup \frac{1}{3}\mathbb{N}$ (Remark~\ref{Rem:DCC}), a small peak can only occur if $d\in \{0,\frac{1}{3},\frac{1}{2}\}.$ 

The case $d_i=0$ is impossible: in that case, $C_i$ is a fibre in $X_i=\mathbb{F}_n$, and thus $M_i=\varnothing$, so $(d_i,M_i)\le (d_{i-1},M_{i-1})$ and $(d_{i},M_i)\le (d_{i+1},M_{i+1})$.

The case $d_i=\frac{1}{3}$ happens only if $X_i=\mathbb{P}^2$ and $C_i$ is a curve of degree $1$. Hence, $X_{i-1}=X_{i+1}=\mathbb{F}_1$ and $d_{i-1}=d_{i+1}=0$.

The case $d_i=\frac{1}{2}$ happens on $X_i=\mathbb{F}_n$. In that case, $C_i$ is a section of $\F_n$ and thus $M_i=\varnothing$. $\varphi_i$ and $\varphi_{i+1}$ cannot be both of type \II, so either $n=0$ or $n=1$. 
\end{rem}

Proposition~\ref{Prop:Tunnel} allows us to replace large peaks by a decomposition of smaller Sarkisov degree. To show it, we will frequently use Lemma~\ref{relationSarkisov}, which is a classical relation between Sarkisov links. 

\begin{lem}\label{relationSarkisov}
Let $p,q\in \mathbb{P}^2$ be two distinct points. Let $\rho_p\colon \F_1\to \p^2$ and $\rho_q\colon \F_1\to \p^2$ be the blow-ups at $p$ and $q$ respectively, which are both Sarkisov links of type $\mathrm{III}$. We denote by $\kappa\colon Z\to \mathbb{P}^2$ the blow-up of $\{p,q\}$. Then we obtain a commutative diagram
\[\xymatrix@R=6mm@C=2cm{
  \mathbb{P}^1&& \mathbb{F}_0\ar[ll]_{\pi_0}\ar[rr]^{\chi} && \mathbb{F}_0\ar[rr]^{\pi_0}&&\mathbb{P}^1\\
    &\ar[lu]_{\pi_1}\mathbb{F}_1\ar@{-->}[ru]_{\varphi_q}\ar[rrd]_{\rho_p}&& Z\ar[ul]^\tau\ar[ur]_\epsilon\ar[d]^{\kappa}\ar[rr]^{\kappa_p}\ar[ll]_{\kappa_q}&& \mathbb{F}_1\ar@{-->}[lu]_{\varphi_p}\ar[lld]^{\rho_q}\ar[ru]^{\pi_1}\\
    &&& \mathbb{P}^2
  }\]
  where $\varphi_p$, $\varphi_q$ are Sarkisov links of type \II and $\chi$ is a Sarkisov link of type \IV. Moreover, $\kappa_p$ and $\kappa_q$ contract the exceptional curves of $p$ and $q$ and $\tau,\epsilon$ contract the strict transform of the line of $\mathbb{P}^2$ through $p$ and $q$. 
 \end{lem} 
\begin{proof}
Let us consider the following diagram:
  \[\xymatrix@R=6mm@C=2cm{
    \mathbb{P}^1&\ar[l]_{\pi_1}\mathbb{F}_1\ar[rrd]_{\rho_p}&& Z\ar[d]^{\kappa}\ar[rr]^{\kappa_p}\ar[ll]_{\kappa_q}&& \mathbb{F}_1\ar[lld]^{\rho_q}\ar[r]^{\pi_1}&\mathbb{P}^1\\
    &&& \mathbb{P}^2
  }\] 
  where $\kappa_q$ and $\kappa_p$ blow-up the points $\hat{q}=\rho_p^{-1}(q)$ and $\hat{p}=\rho_q^{-1}(p)$ respectively. Moreover, the fibres of $\pi_1\colon \mathbb{F}_1\to \p^1$ are sent by $\rho_p$ $($respectively $\rho_q)$ onto the pencil of lines of $\mathbb{P}^2$ through $p$ $($respectively $q)$.
  On the surface $Z$, the strict transform $L_Z\subseteq Z$ of the line of $\p^2$ through $p$ and $q$ is a curve of self-intersection $(-1)$, that is sent by $\kappa_p$ $($respectively $\kappa_q)$ onto the fibre through $\hat{p}$ $($respectively $\hat{q})$.

  As $\hat{p}\in \F_1$ does not belong to $s_1$, there is a Sarkisov link of type \II from $\F_1$ to $\F_0$, centred at $\hat{p}$ $($see Lemma~$\ref{Lem:Sarkisovlink})$, that we denote by $\varphi_p$. As it is the blow-up of $\hat{p}$, followed by the contraction of the strict transform of the fibre through $\hat{p}$, the rational map $\epsilon=\varphi_p\kappa_p$ is a birational morphism $Z\to \F_0$, that is the contraction of the $(-1)$-curve $L_Z$.

  Similarly, there is a Sarkisov link $\varphi_q\colon \F_1\dasharrow \F_0$ of type \II, centred at $\hat{q}$, and $\tau=\varphi_q\kappa_q$ is a birational morphism, that is the contraction of the $(-1)$-curve $L_Z$.

  As both $\tau$ and $\epsilon$ contract the same curve, the rational map $\chi=\epsilon\tau^{-1}$ is an automorphism of $\F_0$. It is a link of type \IV, as it exchanges the two fibrations, that correspond to the lines of $\p^2$ through $p$ and $q$ respectively. This gives the commutative diagram of the statement, where $\rho_p,\rho_q,\varphi_p,\varphi_q$ and $\chi$ are Sarkisov links.
\end{proof}We now apply Lemma~\ref{relationSarkisov} in the case of large peaks. Note  that in the case of a small peak at $(C,\p^2)$, we cannot use Lemma~\ref{relationSarkisov} as in that case the image of the curve $C$ in $\mathbb{F}_0$ (by $\epsilon\kappa^{-1}$ or $\tau\kappa^{-1}$) is a point and thus does not correspond to a Sarkisov pair.

\begin{prop}\label{Prop:Tunnel}Let $(C,X)$, $(C^{\prime},X^{\prime})$, $(C^{\prime\prime},X^{\prime\prime})$ be Sarkisov pairs, with Sarkisov degrees $(d,M)$, $(d^{\prime},M^{\prime})$ and $(d^{\prime\prime},M^{\prime\prime})$ respectively. Let 
\[ \psi\colon (C,X)\dasharrow (C^{\prime},X^{\prime}), \quad \theta\colon (C,X)\dasharrow (C^{\prime\prime},X^{\prime\prime})\]
be two Sarkisov links. Assume moreover that $d> \frac{1}{2}$, $(d,M)\ge (d^{\prime},M^{\prime})$, $(d,M)\ge (d^{\prime\prime},M^{\prime\prime})$, and that $(d,M)$, $(d^{\prime},M^{\prime})$ and $(d^{\prime\prime},M^{\prime\prime})$ are not all three equal $($i.e.~$\theta\psi^{-1}$ has a large peak at $(C,X))$.  Then either $X^{\prime}=X^{\prime\prime}$ and $\theta\psi^{-1}\in \Autz(X^{\prime})$, or we can decompose $\theta\psi^{-1}\colon (C^{\prime},X^{\prime})\dasharrow (C^{\prime\prime},X^{\prime\prime})$ into 
\[\theta\psi^{-1}=\varphi_r \varphi_{r-1}\cdots \varphi_1,\]
 where $\varphi_i\colon (C_{i-1},X_{i-1})\dasharrow (C_i,X_i)$ is a Sarkisov link for each $i\in \{1,\ldots,r\}$, with $(C_0,X_0)=(C^{\prime},X^{\prime})$, $(C_r,X_r)=(C^{\prime\prime},X^{\prime\prime})$, and where for each $i\in \{1,\ldots,r-1\}$, the Sarkisov degree $(d_i,M_i)$ of $(C_i,X_i)$ satisfies $(d_i,M_i)<(d,M)$.
\end{prop}
\begin{proof} We consider the different cases of links for $\psi$ and $\theta$. Note that the situation is symmetric, as the inverse of a Sarkisov link is a Sarkisov link. We can thus replace $(\psi,\theta)$ with $(\theta,\psi)$ if needed. This reduces the number of cases to the following:
\begin{enumerate}[\rm \bf (A)]
    \item \label{peakA} $X=\mathbb{P}^2$, both $\psi$ and $\theta$ are of type $\mathrm{I}$.
    
    \item \label{peakB}$X=\mathbb{F}_n$, $n\geqslant 0$ and $\psi, \theta$ are both of type $\mathrm{II}$.

    \item \label{peakC} $X=\mathbb{F}_1$, $\theta$ is of type $\mathrm{II}$ and $\psi$ is of type $\mathrm{III}$.

    \item \label{peakD} $X=\mathbb{F}_1$ and $\psi$, $\theta$ both are of type $\mathrm{III}$.

    \item \label{peakE} $X=\mathbb{F}_0$, $\psi$ is of type $\mathrm{II}$ and $\theta$ is of type $\mathrm{IV}$.
    
    \item \label{peakF} $X=\mathbb{F}_0$ and both $\theta$ and $\psi$ are of type $\mathrm{IV}$. 

\end{enumerate}

\ref{peakA}: As $\psi$ and $\theta$ are links of type $\mathrm{I}$, they correspond to the blow-ups of $p\in \mathbb{P}^2$ and $q \in\mathbb{P}^2$ respectively.  If $p=q$, then $X^{\prime}=X^{\prime\prime}=\mathbb{F}_1$ and $\theta\psi^{-1}\in \Autz(\mathbb{F}_1)$, so we are done. We thus assume that $p\not=q$. By Lemma~\ref{relationSarkisov}, we have a commutative diagram
  \[\xymatrix@R=6mm@C=2cm{
  & \mathbb{F}_0\ar[rr]^{\varphi_2} && \mathbb{F}_0\ar@{-->}[rd]^{\varphi_3}\\
    \mathbb{F}_1\ar@{-->}[ru]^{\varphi_1}&& Z\ar[lu]_{\tau_1}\ar[ru]^{\tau_2}\ar[d]^{\kappa}\ar[rr]^{\kappa_2}\ar[ll]_{\kappa_1}&& \mathbb{F}_1\\
    && \mathbb{P}^2\ar@{-->}[llu]^{\psi}\ar@{-->}[rru]_{\theta}
  }\]  
  where $\varphi_1,\varphi_2,\varphi_3$ are Sarkisov links of type \II, \IV, \II respectively. As $d>\frac{1}{3}$, the curve $C$ does not have degree $1$ in $\mathbb{P}^2$ and its strict transform $\tilde{C}\subseteq Z$ is thus not contracted by $\tau_1$ or $\tau_2$ (Lemma~\ref{relationSarkisov}), so $C_1=\tau_1(\tilde{C})$ and $C_2=\tau_2(\tilde{C})$ are two curves of $\F_0=X_1=X_2$ and we obtain a decomposition $\theta\psi^{-1}=\varphi_3\varphi_2\varphi_1$  as in the statement. It remains to compute the degrees $(d_1,M_1)$ and $(d_2,M_2)$ of $(C_1,X_1)$, $(C_2,X_2)$ and to check that $(d_i,M_i)<(d,M)$ for $i\in \{1,2\}$.
  
As $(d,M)\ge (d^{\prime},M^{\prime})$ and $(d,M)\ge (d^{\prime\prime},M^{\prime\prime})$, we have $m_{p}(C)\ge d$ and $m_{q}(C)\ge d$ (Lemma~\ref{lem:Sarkisovdecrease}\ref{IneqTypeI}). Writing $\tilde{q}=\psi(q)$ and $\tilde{p}=\theta(p)$, which are the centres of $\varphi_1$ and $\varphi_3^{-1}$ respectively, we have $m_{\tilde{q}}(C')=m_q(C)$ and $m_{\tilde{p}}(C^{\prime\prime})=m_p(C)$. We obtain $m_{\tilde{q}}(C^{\prime})=m_{q}(C)\ge d\ge d^{\prime}$ and  $m_{\tilde{p}}(C^{\prime\prime})=m_{p}(C)\ge d\ge d^{\prime\prime}$. Applying this to the two links $\varphi_1$, $\varphi_3^{-1}$ of type $\mathrm{II}$, we obtain, using Lemma~\ref{lem:Sarkisovdecrease}\ref{IneqTypeII}, that $(d_1,M_1)\le (d^{\prime},M^{\prime})\le (d,M)$ and $(d_2,M_2)\le (d^{\prime\prime},M^{\prime\prime})\le (d,M)$. We are thus left to exclude the case where $(d_1,M_1)=(d^{\prime},M^{\prime})=(d,M)$ (or $(d_2,M_2)= (d^{\prime\prime},M^{\prime\prime})= (d,M)$ but we can reduce to the first case by exchanging $\theta$ and $\psi$). The equality $(d^{\prime},M^{\prime})=(d,M)$ yields $m_{p}(C)=d=d^{\prime}=1$ (Lemma~\ref{lem:Sarkisovdecrease}\ref{IneqTypeI}) and the equality  $(d_1,M_1)=(d^{\prime},M^{\prime})$ yields $m_{q}(C)=d^{\prime}$ (Lemma~\ref{lem:Sarkisovdecrease}\ref{IneqTypeII}). We obtain $m_q(C)=d'=1$. But this implies that $(d^{\prime\prime},M^{\prime\prime})= (d,M)$ (Lemma~\ref{lem:Sarkisovdecrease}\ref{IneqTypeI}), contradicting the hypothesis.

\ref{peakB}: Here, $X=\mathbb{F}_n$ for some $n\ge 0$ and  both $\psi$ and $\theta$ are of type $\mathrm{II}$. They are thus centred at points $p_1,p_2\in X$ respectively. If $p_1=p_2$, then $X^{\prime}=X^{\prime\prime}$ and $\theta\psi^{-1}\in \Autz(X^{\prime})$, so we may assume that $p_1\not=p_2$. Lemma~\ref{lem:Sarkisovdecrease}\ref{IneqTypeII} implies that $d=d^{\prime}=d^{\prime\prime}\ge 1$ and that $m_{p_1}(C)\ge d$ and $m_{p_2}(C)\ge d$, with one of these inequalities being strict. The two points $p_1,p_2$ are thus not on the same fibre. We write these fibres as $f_{p_1},f_{p_2}\subseteq X$; these are fibres of two distinct  points of $\mathbb{P}^1$.
Denote by $\eta_i\colon Y_i\to X$ the blow-up of $p_i$, for each $i\in \{1,2\}$, and denote by $\nu_2\colon Z\to Y_1$, $\nu_1\colon Z\to Y_2$ the blow-ups of the preimages of $p_2$, $p_1$ respectively, that we again write $p_2\in Y_1$, $p_1\in Y_2$. The link $\psi$ is obtained by blowing-up $p_1$ (given by $\eta_1$) and then contracting the strict transform $\tilde{f}_{p_1}$ of $f_{p_1}$, onto a point $q_1\in X^{\prime}$. Blowing-up the image $p_2\in X^{\prime}$ of $p_2\in X$ and then contracting the strict transform of $f_{p_2}$ gives a Sarkisov link $\varphi_1\colon X'\dasharrow X_1$. {As in the statement, $C_1$ is the strict transform of $C$ in $X_1$.} We then obtain $\theta\psi^{-1}=\varphi_2\varphi_1$, for two Sarkisov links $\varphi_1\colon X^{\prime}\dasharrow X_1$, $\varphi_2\colon X_1\dasharrow X^{\prime\prime}$, as in the next commutative diagram:
\begin{center}
\begin{tikzpicture}[
    line/.style={gray, line width=1.5pt},
    arrow/.style={black, line width=1.2pt, -{Stealth[length=3mm]}},
    dot/.style={circle, fill=black, inner sep=1.5pt}
]


\draw[line] (2.5,4) -- (3.25,5.5);
\node at (2.8,5.3) {$\tilde{f}_{p_1}$};
\draw[line] (3.4,4) -- (4.15,5.5);
\node at (3.7,5.3) {$\tilde{f}_{p_2}$};
\draw[line] (2.5,4.75) -- (3.25,3.25);
\node at (2.8,3.65) {$E_{p_1}$};
\draw[line] (3.4,4.75) -- (4.15,3.25);
\node at (3.7,3.65) {$E_{p_2}$};

\draw[line] (6.9,7.5) -- (6.9,5.25);
\draw[line] (5.5,6) -- (6.25,7.5);
\node at (5.8,7.3) {$\tilde{f}_{p_1}$};

\node[dot] at (6.9,7.25) {};
\node at (6.6,7.25) {$q_2$};

\draw[line] (5.5,6.75) -- (6.25,5.25);
\node at (5.8,5.65) {$E_{p_1}$};

\draw[line] (6,3.5) -- (6,1.25);
\draw[line] (6.4,2) -- (7.15,3.5);
\node at (6.7,3.3) {$\tilde{f}_{p_2}$};
\draw[line] (6.4,2.75) -- (7.15,1.25);
\node at (6.7,1.65) {$E_{p_2}$};

\node[dot] at (6,1.5) {};
\node at (5.7,1.5) {$p_1$};

\draw[line] (0,7.5) -- (0,5.25);
\node[dot] at (0,5.5) {};
\node at (-0.3,5.5) {$q_1$};

\draw[line] (0.4,6) -- (1.15,7.5);
\node at (0.7,7.3) {$\tilde{f}_{p_2}$};

\draw[line] (0.4,6.75) -- (1.15,5.25);
\node at (0.7,5.65) {$E_{p_2}$};

\draw[line] (0.9,3.5) -- (0.9,1.25);
\draw[line] (-0.5,2) -- (0.25,3.5);
\node at (-0.2,3.3) {$\tilde{f}_{p_1}$};
\draw[line] (-0.5,2.75) -- (0.25,1.25);
\node at (-0.2,1.65) {$E_{p_1}$};

\draw[line] (3,2) -- (3,-0.25);
\draw[line] (3.9,2) -- (3.9,-0.25);

\node[dot] at (3,0) {};
\node at (2.7,0) {$p_1$};
\node at (2.7,0.875) {$f_{p_1}$};

\node[dot] at (3.9,0) {};
\node at (3.6,0) {$p_2$};
\node at (3.6,0.875) {$f_{p_2}$};

\draw[->, thick, dashed] (6.5,0) arc (-75:-15:4); 

\draw[<-, thick, dashed] (9.5,6) arc (15:75:4);

\draw[<-, thick, dashed] (0.5,9) arc (105:165:4); 

\draw[<-, thick, dashed] (-2.5,3) arc (195:265:4); 

\node at (8.6,0.9) {$\theta$};
\node at (-1.7,0.9) {$\psi$};
\node at (-1.7,8.1) {$\varphi_1$};
\node at (8.6,8.1) {$\varphi_2$};

\draw[line] (3,9) -- (3,6.75);
\draw[line] (3.9,9) -- (3.9,6.75);

\node[dot] at (3,8.75) {};
\node at (2.7,8.75) {$q_1$};

\node[dot] at (3.9,8.75) {};
\node at (3.6,8.75) {$q_2$};


\draw[line] (-3,5.5) -- (-3,3.25);
\draw[line] (-2.1,5.5) -- (-2.1,3.25);
\node[dot] at (-3,5.25) {};
\node at (-3.3,5.25) {$q_1$};
\node[dot] at (-2.1,3.5) {};
\node at (-2.4,3.5) {$p_2$};


\draw[line] (9,5.5) -- (9,3.25);
\draw[line] (9.9,5.5) -- (9.9,3.25);
\node[dot] at (9,3.5) {};
\node at (8.7,3.5) {$p_1$};
\node[dot] at (9.9,5.25) {};
\node at (9.6,5.25) {$q_2$};

\draw[arrow] (4.25,4.55) -- (5.1,6.375);
\node at (4.75,5) {$\kappa_1$};

\draw[arrow] (4.25,4.2) -- (5.1,2.375);
\node at (4.75,3.8) {$\nu_1$};

\draw[arrow] (5.1,1.2) -- (4.1,0.375);
\node at (4.6,1.1) {$\eta_2$};

\draw[arrow] (2.25,4.2) -- (1.2,2.375);
\node at (1.7,3.8) {$\nu_2$};
\draw[arrow] (1.2,1.2) -- (2.4,0.375);
\node at (1.8,1.1) {$\eta_1$};
\draw[arrow] (1.2,6.9) -- (2.4,7.9);
\draw[arrow] (5.1,6.9) -- (4.25,7.9);
\draw[arrow]  (7.25,6.375) -- (8.1,4.55);
\draw[arrow] (7.25,2.375) -- (8.1,4.2)  ;

\draw[arrow]  (-0.75,6.375) -- (-1.8,4.55)  ;
\draw[arrow]  (-0.75,2.375) -- (-1.8,4.2)  ;

\draw[arrow] (2.25,4.55) -- (1.2,6.375);
\node at (1.7,5) {$\kappa_2$};

\node[dot] at (0.9,1.5) {};
\node at (1.25,1.5) {$p_2$};

\end{tikzpicture}\end{center}
For $i\in \{1,2\}$, the sum $\tilde{f}_{p_i}+E_{p_i}$  in $Z$ is the pull-back of $f_{p_i}\subseteq X$ and its intersection with the pull-back of $C$ is $2d$. We thus obtain that the multiplicity of $C_1$ at $q_i\in X_1$, the point where $\tilde{f}_{p_i}$ is contracted, satisfies $m_{q_i}(C_1)+m_{p_i}(C)=2d$. Now since $m_{p_i}(C) \geqslant d$, it follows that $m_{q_i}(C_1)\leqslant  d \leqslant m_{p_i}(C)$.  As one of the inequalities $m_{p_1}(C)\ge d$ and $m_{p_2}(C)\ge d$ is strict, one of the inequalities $m_{q_1}(C_1)\le m_{p_1}(C)$ and $m_{q_2}(C_1)\le m_{p_2}(C)$ is strict, so $(d_1,M_1)<(d,M)$.

\ref{peakC}: Here $\psi$ contracts the section $s_1$ to a point $q'$ of $X^{\prime}=\mathbb{P}^2$ and $\theta$ is centred at a point $p$ on a fibre $f_p$ of $X$. 

As $(d,M)\geqslant (d^{\prime},M^{\prime})$, we have $C\cdot s_1\le d$, with an equality only possible if $d=1$, in which case $(d,M)=(d^\prime,M^\prime)$ (Lemma~\ref{lem:Sarkisovdecrease}\ref{IneqTypeIII}).

As $(d,M) \geqslant (d^{\prime \prime}, M^{\prime \prime})$ and $d>\frac{1}{2}$, we have $d\le m_p(C)$, with equality if and only if $(d,M)=(d^{\prime \prime}, M^{\prime \prime})$ (Lemma~\ref{lem:Sarkisovdecrease}\ref{IneqTypeII}).

We obtain $C\cdot s_1\le d\le m_p(C)$, with one inequality being strict. This implies that $p \notin s_1$ and thus that $X''= \mathbb{F}_0$ and that $\theta\psi^{-1}\colon X'=\mathbb{P}^2\dasharrow X''=\mathbb{F}_0$ is the blow-up of $q'$ and $p'=\psi(p)\in \mathbb{P}^2$, followed by the contraction of the strict transform of the line through the two points. The situation is thus again as in Lemma~\ref{relationSarkisov}. The fibres on $X^{\prime \prime}$ correspond to the lines of $\mathbb{P}^2$ through $q'$. We may exchange the roles of $q'$ and $p'$ and decompose $\theta\psi^{-1}$ as $\theta\psi^{-1}=\varphi_3\varphi_2\varphi_1$, where  $\varphi_1\colon (C^{\prime},X^{\prime}) \dasharrow (C_1,X_1=\mathbb{F}_1)$, is the blow-up of $p'$ (Sarkisov link of type \I), $\varphi_2\colon (C_1,X_1)\dasharrow (C_2,X_2=\mathbb{F}_0)$ is a Sarkisov link of type \II centred at $\tilde{q}=\varphi_1(q')\in X_1$,  and $\varphi_3\in \Aut(\mathbb{F}_0)$ is of type \IV.
\[\xymatrix@R=5mm@C=2cm{
  & \mathbb{F}_0\ar[rr]^{\varphi_3} && \mathbb{F}_0\\
    \mathbb{F}_1\ar@{-->}[ru]^{\varphi_2}&& Z\ar[lu]\ar[ru]\ar[d]\ar[rr]\ar[ll]&& \mathbb{F}_1\ar[lld]^{\psi}\ar@{-->}[lu]_{\theta}\\
    && \mathbb{P}^2\ar@{-->}[llu]^{\varphi_1}
  }\] 
It remains to check that for each $i\in \{1,2\}$, the Sarkisov degree $(d_i,M_i)$ of $(C_i,X_i)$ satisfies $(d_i,M_i)<(d,M)$. We have $d^{\prime}=\frac{2d+C\cdot s_1}{3}$ (Lemma~\ref{lem:Sarkisovdecrease}\ref{IneqTypeIII}) and $m_{p'}(C^{\prime})=m_p(C)$. Hence, $d_1\stackrel{\text{Lemma~\ref{lem:Sarkisovdecrease}\ref{IneqTypeI}}}{=}(3d^{\prime}-m_{p'}(C^{\prime}))/2=(2d+C\cdot s_1-m_p(C))/2<d$ since $C\cdot s_1<m_p(C)$. This yields $(d_1,M_1)<(d,M)$. As $\varphi_2\colon (C_1,X_1)\dasharrow (C_2,X_2)$ is of type II, we have $d_2=d_1$ (Lemma~\ref{lem:Sarkisovdecrease}\ref{IneqTypeII}), so $(d_2,M_2)<(d,M)$.

\smallskip
\noindent
\ref{peakD}:  Here both $\psi$, $\theta$  are of type $\mathrm{III}$ and so correspond to the contraction of $s_1$ onto a point of $\mathbb{P}^2$. This yields $X^{\prime}=X^{\prime\prime}$ and $\theta\psi^{-1}\in \Autz(X^{\prime})$.

\ref{peakE}: Here $X=\mathbb{F}_0$, $\psi$ is centred at a point $p$ on a fibre $f_p$ of $X$ and $\theta$ is of type $\mathrm{IV}$. So $X^{\prime}=\mathbb{F}_1$ and $X^{\prime\prime}=\mathbb{F}_0$.

We denote by $\varphi_1\colon (C^\prime,X^\prime)\to (C_1,X_1)$ the contraction of the negative section $s_1\subseteq X^{\prime}=\mathbb{F}_1$ onto $q\in \mathbb{P}^2$. As $\psi^{-1}\colon X^{\prime}\dasharrow X=\mathbb{F}_0$, it is centred at a point $r^\prime\in  X^{\prime}=\mathbb{F}_1$ that is outside of $s_1$, so $r=\varphi_1(r^\prime)\in \mathbb{P}^2$ is distinct from $q$. We obtain that $\psi^{-1}\varphi_1^{-1}\colon \mathbb{P}^2\dasharrow X=\mathbb{F}_0$ is the blow-up of $q$ and $r$ followed by the contraction of the strict transform of the line through $q$ and $r$, and the fibres on $X$ correspond to the lines through $q$. This gives again a situation as in Lemma~\ref{relationSarkisov}. We denote by $\varphi_2\colon (C_1,X_1)\dasharrow (C_2,X_2=\mathbb{F}_1)$ the blow-up of $r$, and find $\theta\psi^{-1}=\varphi_3\varphi_2\varphi_1$, where $\varphi_3\colon (C_2,X_2)\dasharrow (C_3,X_3)=(C^{\prime\prime},X^{\prime\prime}=\mathbb{F}_0)$ is a Sarkisov link of type II centred at $\varphi_2(q)$.
\[\xymatrix@R=5mm@C=2cm{
  & \mathbb{F}_0 && \ar[ll]_{\theta}\mathbb{F}_0\ar@{-->}[rd]^{\psi}\\
    \mathbb{F}_1\ar@{-->}[ru]^{\varphi_3}&& Z\ar[lu]\ar[ru]\ar[d]\ar[rr]\ar[ll]&& \mathbb{F}_1\ar[lld]^{\varphi_1}\\
    && \mathbb{P}^2\ar@{-->}[llu]^{\varphi_2}
  }\]
It remains to check that for each $i\in \{1,2\}$, the Sarkisov degree $(d_i,M_i)$ of $(C_i,X_i)$ satisfies $(d_i,M_i)<(d,M)$. Let $s_p\subset X=\mathbb{F}_0$ be the section of self-intersection $0$ passing through $p$.
We have $d=\frac{C\cdot f_p}{2}$ and $d^{\prime \prime}=\frac{C\cdot s_p}{2}$  (Lemma~\ref{lem:Sarkisovdecrease}\ref{IneqTypeIV}).
As $d>\frac{1}{2}$ and  $(d,M)\geqslant (d^{\prime},M^{\prime})$ and $(d,M) \geqslant (d^{\prime \prime}, M^{\prime \prime})$ with one inequality being strict, we have $C\cdot s_p\le C\cdot f_p \le 2m_p(C)$ (Lemma~\ref{lem:Sarkisovdecrease}\ref{IneqTypeII}), with one inequality being strict.

As $\varphi_3^{-1}$ is centred at $\theta(p)$, the inequality $m_p(C)>\frac{C\cdot s_p}{2}=d''$ yields $(d_2,M_2)<(d^{\prime \prime},M^{\prime\prime})$ if $d'' >1/2$. If $d''=1/2$, then $d_2=d''<d$ (Lemma~\ref{lem:Sarkisovdecrease}\ref{IneqTypeII}). Therefore, in both situations we have $(d_2,M_2)<(d,M)$.

To calculate $d_1$, we can use that $\varphi_1\psi\colon X=\mathbb{F}_0\dasharrow \mathbb{P}^2$ blows-up $p$ and then contracts the strict transform of the two curves $s_p$ and $f_p$. Hence $\varphi_1\psi$ is given by the linear system on $X=\mathbb{F}_0$ of curves of bidegree $(1,1)$ through $p$. This gives 
\[3d_1=\deg(C_1)=C\cdot (f_p+s_p)-m_p(C)<C\cdot (f_p+\frac{s_p}{2})\le \frac{3 C\cdot f_p}{2}=3d,\]
so $d_1<d$.

\ref{peakF}: Here both $\psi$, $\theta$  are of type $\mathrm{IV}$ and thus are automorphisms of $X=\mathbb{F}_0$ exchanging the two fibrations. This yields $X^{\prime}=X^{\prime\prime}$ and $\theta\psi^{-1}\in \Autz(X^{\prime})$.
\end{proof}

\begin{thm}\label{ThmNoPeak}
Let $(C,X)$ and $(C^{\prime},X^{\prime})$ be two Sarkisov pairs. Let $\varphi\colon (C,X)\dasharrow (C^{\prime},X^{\prime})$ be a birational map that can be decomposed as 
\[\varphi=\varphi_s \varphi_{s-1}\cdots \varphi_1,\]
where $\varphi_i\colon (C_{i-1},X_{i-1})\dasharrow (C_i,X_i)$ is a Sarkisov link between Sarkisov pairs for each $i\in \{1,\ldots,s\}$, where $(C_0,X_0)=(C,X)$ and $(C_s,X_s)=(C^{\prime},X^{\prime})$.

Then, either $X=X'$ and $\varphi\in \Autz(X)$, or there exists another decomposition $\varphi=\psi_r\cdots \psi_1$, where $\psi_i\colon (C_{i-1}^\prime,X_{i-1}^\prime)\dasharrow (C_i^\prime,X_i^\prime)$ is a Sarkisov link between Sarkisov pairs for each $i\in \{1,\ldots,r\}$, where $(C_0^\prime,X_0^\prime)=(C,X)$ and $(C_r^\prime,X_r^\prime)=(C^{\prime},X^{\prime})$, and which does not have any large peak.
\end{thm}
\begin{proof} We  consider the sequence of Sarkisov degrees  
\[(d,M)=(d_0,M_0), (d_1,M_1), (d_2,M_2),\dots, (d_s,M_s)=(d^{\prime},M^{\prime})\]
of $(C,X)=(C_0,X_0)$, $(C_1,X_1)$ $\ldots$, $(C_{s-1},X_{s-1})$, $(C_s,X_s)=(C',X')$.

For $i\in \{1,\ldots,s-1\}$, we have a peak at $(C_i,X_i)$ if $(d_i,M_i)\ge (d_{i+1},M_{i+1})$ and $(d_i,M_i)\ge (d_{i-1},M_{i-1})$, with at least one inequality being strict (Definition~\ref{Defi:Peak}). The peak is large if $d_i>\frac{1}{2}$ and is small otherwise, in which case $d_i\in \{\frac{1}{2},\frac{1}{3}\}$ (see Remark~\ref{Rem:Smallpeak}). If there is no large peak, then the result holds. Otherwise, we denote by $I\subseteq \{1,\ldots,s-1\}$ the set of indices such that we have a large peak at $(C_i,X_i)$, denote by $m=\max_{i\in I} (d_i,M_i)$ the maximal Sarkisov degree of a large peak and $r=\#\{1\le i\le s-1\mid (d_i,M_i)=m\}$ the number of $(C_i,X_i)$ with this value (being large peaks or not). We proceed by induction on the pairs $(m,r)$, ordered lexicographically. As the set of Sarkisov degrees has the DCC condition (Remark~\ref{Rem:DCC}), the set of such pairs also has.

Let us take a large peak $i\in I$ with highest Sarkisov degree $(d_i,M_i)=m$ among all large peaks. 

If $X_{i-1}=X_{i+1}$ and $\tau=\varphi_{i+1}\varphi_i\in \Autz(X_{i-1})$, we can remove $\varphi_{i+1}$ and $\varphi_i$, and then replace $\varphi_{i-1}$ with $\tau\varphi_{i-1}$  or $\varphi_{i+2}$  with $\varphi_{i+2}\tau$ if $s>2$, or go to the case $X=X'$, $\varphi\in \Autz(X)$ if $s=2$. Otherwise, Proposition~\ref{Prop:Tunnel} proves the existence of a decomposition of the product $\varphi_{i+1}\varphi_i\colon (C_{i-1},X_{i-1})\dasharrow (C_{i+1},X_{i+1})$ into a sequence of Sarkisov links passing only through pairs with Sarkisov degree smaller than $(d_i,M_i)$ and not equal to it. We can thus replace $\varphi_{i+1}$ and $\varphi_i$ with this new composition. 
 
 In both cases, we have decreased $(m,r)$, so the result holds by induction.
\end{proof}
\subsection{Minimal Sarkisov pairs}
\begin{lem}\label{Lem:SmallDegree}
Let $(C,X)$ be a Sarkisov pair with Sarkisov degree $(d,M)$. If $d\in \{\frac{1}{2},\frac{1}{3}\}$, there exists a birational map $\varphi\colon (C,X)\dasharrow (C^\prime,X^\prime)$ such that the Sarkisov degree $(d^\prime,M^\prime)$ of $(C^\prime,X^\prime)$ satisfies $d^\prime=0$. Moreover, if $d=\frac{1}{3}$, then $\varphi$ can be chosen to be a Sarkisov link of type \I.
\end{lem}
\begin{proof}
If $d=\frac{1}{3}$, then $C$ has degree $1$ in $X=\p^2$. It suffices to choose for $\varphi$ a link of type \I centred at one point of $C$.

 If $d=\frac{1}{2}$, then $C$ is a section of $X=\mathbb{F}_m$. Performing Sarkisov links of type \II at a general point of $C$ we decrease $C^2$ by $1$ and performing Sarkisov links of type \II at a point of $X\setminus C$, we increase $C^2$. After finitely many such links, we obtain a birational map $(C,X)\dasharrow (C_1,X_1)$ where $X_1=\mathbb{F}_n$, $C_1\cdot f_n=1$ and  $(C_1)^2=1$. We write $C_1=as_n+bf_n$ with $a,b\in \Z$ (Lemma~\ref{Lem:Fnintersection}). Then, $a=f_n\cdot C_1=1$, $0\le s_n\cdot C_1=b-n$ and $1=(C_1)^2=-n+2b$ gives $n=b=1$ (again using Lemma~\ref{Lem:Fnintersection}). We can then apply a link $(C_1,X_1)\to (C_2,X_2)$ of type \III, where $C_2$ has degree $1$ in $\mathbb{P}^2$, so $d^\prime=\frac{1}{3}$. We then apply a link of type \I as before.
\end{proof}

\begin{prop}\label{Prop:Minimal}
Let $(C,X)$ be a Sarkisov pair with Sarkisov degree $(d,M)$.  The following conditions are equivalent:
\begin{enumerate}
    \item  \label{Birationalminimal}
    For each {\bf birational map} $\varphi\colon (C,X)\dasharrow (C^{\prime},X^{\prime})$, where $(C^{\prime},X^{\prime})$ is a Sarkisov pair, the Sarkisov degree $(d^{\prime},M^{\prime})$ of $(C^{\prime},X^{\prime})$ satisfies $(d^{\prime},M^{\prime})\ge (d,M)$.
    \item \label{Sarkisovminimal}
    $d\not=\frac{1}{2}$ and for each {\bf Sarkisov link} $\varphi\colon (C,X)\dasharrow (C^{\prime},X^{\prime}) $, where $(C^{\prime},X^{\prime})$ is a Sarkisov pair, the Sarkisov degree $(d^{\prime},M^{\prime})$ of $(C^{\prime},X^{\prime})$ satisfies $(d^{\prime},M^{\prime})\ge (d,M)$.
\end{enumerate}
\end{prop}
\begin{proof}

$\ref{Birationalminimal}\Rightarrow \ref{Sarkisovminimal}$: As every Sarkisov link is a birational map, we only need to show that $d=\frac{1}{2}$ is impossible when $\ref{Birationalminimal}$ is satisfied. This follows from Lemma~\ref{Lem:SmallDegree}.

$\ref{Sarkisovminimal}\Rightarrow \ref{Birationalminimal}$: As \ref{Sarkisovminimal} is satisfied, we have $d\not=\frac{1}{2}$ by hypothesis, and $d\not=\frac{1}{3}$ by Lemma~\ref{Lem:SmallDegree}. If $d=0$, then $C$ is a fibre in $X=\mathbb{F}_m$, so $(d,M)=(0,\varnothing)\le (d^\prime,M^\prime)$ for each Sarkisov degree. Hence, \ref{Birationalminimal} is satisfied. We may now assume that $d>\frac{1}{2}$. Let $\varphi\colon (C,X)\dasharrow (C^{\prime},X^{\prime})$ be a birational map, where $(C^{\prime},X^{\prime})$ is a Sarkisov pair, and denote by $(d^{\prime},M^{\prime})$ the Sarkisov degree of $(C^{\prime},X^{\prime})$. We want to prove that $(d',M')\ge (d,M)$. If $X=X^\prime$ and $\varphi\in \Autz(X)$, then $(d^{\prime},M^{\prime})=(d,M)$.

Otherwise, we use Theorem~\ref{thm:factorisation} and decompose $\varphi$ as $\varphi=\varphi_s \varphi_{s-1}\cdots \varphi_1$, where $\varphi_i\colon X_{i-1}\dasharrow X_i$ is a Sarkisov link for each $i\in \{1,\ldots,s\}$, $X_0=X$ and $X_s=X^\prime$. 

Suppose first that there exists $j\in \{1,\ldots,s\}$ such that $\varphi_j\cdots \varphi_1$ contracts $C$ onto a point, and choose $j$ minimal with this property. The only curves contracted by a Sarkisov link are fibres in $\mathbb{F}_n$ or the negative section $s_1\subseteq \F_1$. 
As $d>\frac{1}{2}$, the map $\varphi_1$ does not contract $C$, so $j\ge 2$. We write $C_{j-1}=\varphi_{j-1}\cdots \varphi_1(C)$, that is a curve in $X_{j-1}$ such that $(C_{j-1},X_{j-1})$ has Sarkisov degree $(d_{j-1},M_{j-1})$, with $d_{j-1}\in \{0,\frac{1}{2}\}.$ As $d>\frac{1}{2}\ge d_{j-1}$, we cannot have $X_{j-1}=X$ and $\varphi_{j-1}\cdots \varphi_1\in \Autz(X)$. Hence, Theorem~\ref{ThmNoPeak} implies that we can write $\varphi_{j-1}\cdots \varphi_1$ as $\psi_r\cdots \psi_1$, where $\psi_i\colon (C_{i-1}^\prime,X_{i-1}^\prime)\dasharrow (C_i^\prime,X_i^\prime)$ is a Sarkisov link for each $i\in \{1,\ldots,r\}$, where $(C_0^\prime,X_0^\prime)=(C,X)$ and $(C_r^\prime,X_r^\prime)=(C_{j-1},X_{j-1})$, and which does not have any large peak. Let us write $(d_i',M_i')$ the Sarkisov degree of $(C_i^\prime,X_i^\prime)$. By \ref{Sarkisovminimal}, we have $(d_1',M_1')\ge (d_0',M_0')=(d,M)$, so $d_1'\ge d_0'=d>\frac{1}{2}$. Proceeding by induction, we find that $d_i'>\frac{1}{2}$ and $(d_i',M_i')\ge(d_{i-1}',M_{i-1}')$ for each $i\in \{1,\ldots,r\}$. This contradicts $d_r'=d_{j-1}\le \frac{1}{2}$.

We may thus assume that $C_i=\varphi_i\cdots \varphi_1(C)\subseteq X_i$ is a curve for each $i\in \{1,\ldots,s\}$. Hence, $\varphi_i\colon (C_{i-1},X_{i-1})\dasharrow (C_i,X_i)$ is a Sarkisov link between Sarkisov pairs for each $i\in \{1,\ldots,s\}$. By Theorem~\ref{ThmNoPeak}, there exists another decomposition $\varphi=\psi_r\cdots \psi_1$, where $\psi_i\colon (C_{i-1}^\prime,X_{i-1}^\prime)\dasharrow (C_i^\prime,X_i^\prime)$ is a Sarkisov link for each $i\in \{1,\ldots,r\}$, where $(C_0^\prime,X_0^\prime)=(C,X)$ and $(C_r^\prime,X_r^\prime)=(C^{\prime},X^{\prime})$, and which does not have any large peak. We consider the sequence of Sarkisov degrees  
\[(d,M)=(d_0',M_0'), (d_1',M_1'), (d_2',M_2'),\dots, (d_r',M_r')=(d^{\prime},M^{\prime}).\]
As $(d_0',M_0')\le (d_1',M_1')$  and $d_0'>\frac{1}{2}$ and as the sequence is without large peak, we find by induction that  
\[(d_0',M_0')\le (d_1',M_1')\le (d_2',M_2')\le \dots \le(d_r',M_r')=(d^{\prime},M^{\prime}).\]
This proves \ref{Birationalminimal}.
\end{proof}

\begin{Defn}
A Sarkisov pair $(C,X)$ is said to be a {\bf minimal Sarkisov pair} if it satisfies the equivalent conditions of Proposition~$\ref{Prop:Minimal}$. Condition~\ref{Birationalminimal} explains the name. Condition~\ref{Sarkisovminimal} gives an easy way to check if a pair is minimal $($see also Algorithm~$\ref{AlgoCX}$ below$)$.
\end{Defn}

\begin{prop}\label{PropFlat}
Let $(C,X)$ and $(C^\prime,X^\prime)$ be two minimal Sarkisov pairs with Sarkisov degrees $(d,M)$ and $(d^\prime,M^\prime)$ and let $\varphi\colon (C,X)\dasharrow (C^{\prime},X^{\prime})$ be a birational map. 

If $d=0$, then $(d^\prime,M^\prime)=(d,M)=(0,\varnothing)$.

If $d\not=0$, then $d>\frac{1}{2}$ and either $X=X^{\prime}$ and $\varphi\in \Autz(X)$, or $\varphi$ can be decomposed as  $\varphi=\varphi_s \varphi_{s-1}\cdots \varphi_1,$ where $\varphi_i\colon (C_{i-1},X_{i-1})\dasharrow (C_i,X_i)$ is a Sarkisov link for each $i\in \{1,\ldots,s\}$, where $(C_0,X_0)=(C,X)$ and $(C_s,X_s)=(C^{\prime},X^{\prime})$, and where the Sarkisov degrees $(d_i,M_i)$ of $(C_i,X_i)$ satisfy
    \[(d_0,M_0)= (d_1,M_1)= (d_2,M_2)= \cdots = (d_s,M_s).\]
\end{prop}
\begin{proof}As both $(C,X)$ and $(C',X')$ are minimal Sarkisov pairs, we have $(d,M)=(d',M')$. This gives the result if $d=0$ or if $X=X^{\prime}$ and $\varphi\in \Autz(X)$.

We then assume that $d\not=0$. By Proposition~\ref{Prop:Minimal}, we have $d>\frac{1}{2}$. 
Now by Theorem~\ref{thm:factorisation} we decompose $\varphi$ as $\varphi=\varphi_s \varphi_{s-1}\cdots \varphi_1$, where $\varphi_i\colon X_{i-1}\dasharrow X_i$ is a Sarkisov link for each $i\in \{1,\ldots,s\}$, $X_0=X$ and $X_s=X^\prime$. As $(C,X)$ is minimal and $d>\frac{1}{2}$, $C_i=\varphi_i\cdots \varphi_1(C)$ is a curve in $X_i$ for each $i$ and the Sarkisov degree $(d_i,M_i)$ of $(C_i,X_i)$ satisfies $d_i>\frac{1}{2}$. 
We then apply Theorem~\ref{ThmNoPeak} and find  there exists another decomposition $\varphi=\psi_r\cdots \psi_1$, where $\psi_i\colon (C_{i-1}^\prime,X_{i-1}^\prime)\dasharrow (C_i^\prime,X_i^\prime)$ is a Sarkisov link for each $i\in \{1,\ldots,r\}$, where $(C_0^\prime,X_0^\prime)=(C,X)$ and $(C_r^\prime,X_r^\prime)=(C^{\prime},X^{\prime})$, and which does not have any large peak. We consider the sequence of Sarkisov degrees  
\[(d,M)=(d_0',M_0'), (d_1',M_1'), (d_2',M_2'),\dots, (d_r',M_r')=(d^{\prime},M^{\prime}).\] 
As $d_i'\geqslant d_0'>\frac{1}{2}$ for each $i$, we also do not have any small peak. This gives $(d_0',M_0')= (d_1',M_1')= (d_2',M_2')= \cdots = (d_r',M_r')$.
\end{proof}

\begin{Algo}\label{AlgoCX}Let $(C,X)$ be a Sarkisov pair, with Sarkisov degree $(d,M)$.

If $d=0$, the pair $(C,X)$ is minimal. If $d=\frac{1}{3}$ (respectively $d=\frac{1}{2}$), we use Lemma~\ref{Lem:SmallDegree}  to obtain a birational map $(C,X)\dasharrow (C^\prime,X^\prime)$ that is a Sarkisov link (respectively a composition of Sarkisov links) such that the Sarkisov degree of $(C^\prime,X^\prime)$ is $(0,\varnothing)$.

Assume that $d>\frac{1}{2}$. If there exists a Sarkisov link $\varphi\colon (C,X)\dasharrow (C^{\prime},X^{\prime})$, where $(C^{\prime},X^{\prime})$ is a Sarkisov pair whose Sarkisov degree $(d^{\prime},M^{\prime})$ satisfies $(d^{\prime},M^{\prime})<(d,M)$, we choose $(C^{\prime},X^{\prime})$ with $(d^{\prime},M^{\prime})$ minimal and replace $(C,X)$ with $(C^{\prime},X^{\prime})$ and continue the algorithm.

Otherwise, $(C,X)$ is a minimal Sarkisov pair and we stop the algorithm.
\end{Algo}

\begin{lem}Let $(C,X)$ be a Sarkisov pair. 

After applying  Algorithm~$\ref{AlgoCX}$, one ends up after finitely many steps with a minimal Sarkisov pair $(C^{\prime},X^{\prime})$ birational to $(C,X)$.
\end{lem}

\begin{proof} 
At each step of Algorithm~$\ref{AlgoCX}$, $(C_i,X_i) \dasharrow (C_{i+1},X_{i+1})$, the Sarkisov degree decreases, i.e., $(d_i,M_i)>(d_{i+1},M_{i+1})$. That means either $d_i>d_{i+1}$ or $d_i=d_{i+1}$ and $M_i>M_{i+1}$. As the set of Sarkisov degrees has the DCC condition (Remark~\ref{Rem:DCC}), this algorithm will end after finitely many steps, with a Sarkisov pair $(C^{\prime},X^{\prime})$ birational to $(C,X)$, satisfying Condition~\ref{Sarkisovminimal} of Proposition~\ref{Prop:Minimal}. It is thus a minimal Sarkisov pair.  
\end{proof}

\section{Sarkisov pairs associated to the closures of non-rectifiable lines }
\label{Sec:SarkiNonRec}
We now apply Sarkisov pairs to the projective curves obtained as the closures of lines in the affine plane. 

\subsection{Minimal pairs associated to affine lines in the plane}
In this subsection, we assume that the ground field $\kk$ is algebraically closed. We start by fixing a standard open subset of $\p^2$ and $\F_n$ isomorphic to $\A^2$. We will then construct minimal pairs using non-rectifiable lines in the affine plane.

\begin{Defn}\label{UP2}
We denote by $U_{\p^2}\subseteq \p^2$ the open subset given by
\[ U_{\p^2}=\{[x_0:x_1:x_2]\in \p^2\mid x_0\not=0\},\]
and denote by $\iota_{\p^2}$ the isomorphism
\[\iota_{\p^2}\colon \mathbb{A}^2\iso U_{\p^2}, (x,y)\mapsto [1:x:y].\]
\end{Defn}
\begin{Defn}\label{UFn}
Let $n\ge 0$. We denote by $U_{\F_n}\subseteq \F_n$ the open subset
\[U_{\F_n}=\mathbb{F}_n\setminus (s_n \cup f_n)=\{[x_0:x_1;y_0:y_1]\in \F_n \mid x_0y_0\not=0\},\]
where $s_n,f_n\subseteq \mathbb{F}_n$ are as in Definition~$\ref{Def:Fn}$ given by $x_0=0$ and $y_0=0$ respectively. We denote by $\iota_{\F_n}$ the isomorphism 
\[\iota_{\F_n}\colon \mathbb{A}^2\iso U_{\F_n}, (x,y)\mapsto [1:x;1:y].\]
\end{Defn}
\begin{lem}\label{Lem:OneplaceInf}
Let $(C,X)$ be a Sarkisov pair, and assume that $\Gamma=C\cap U_X\simeq \A^1$. 

Then, $C\setminus \Gamma$ consists of a single point $q\in C$, and one of the following holds:
\begin{enumerate}
    \item 
     $q$ is a smooth point of $C$ and $C$ is isomorphic to $\p^1$.
    \item 
    $q$ is the unique point  of $C$ that is singular.
\end{enumerate}
\end{lem}
\begin{proof}
    Let $\tau\colon \A^1\to \Gamma$ be an isomorphism. We embed $\A^1$ into $\p^1$ via $t\mapsto [t:1]$ and extend $\tau$ to a unique rational map $\hat\tau\colon \p^1\dasharrow X$. As $X$ is projective, $\hat\tau$ is a morphism, and the image of $[1:0]=\p^1\setminus \A^1$ is thus a  point $q\in X$. Moreover, $q$ belongs to $C$, as $C$ is closed and contains $\Gamma$. Since $C$ is irreducible, it is equal to $\hat\tau(\p^1)$, and thus $\hat\tau$ is a birational morphism $\p^1\to C$. If $C$ is smooth, then $\hat\tau$ is an isomorphism, and if $C$ is singular, its only singular point is $q$, as $C\setminus \{q\}=\Gamma$ is smooth.
\end{proof}
Lemmas~\ref{qinP2} and \ref{qinFn} compute the point $q$ of Lemma~\ref{Lem:OneplaceInf} explicitly and its multiplicity, using a parametrisation of the line $\Gamma$ in $\A^2$.
\begin{lem}\label{qinP2}
Let $\nu\colon \A^1\to \A^2, t\mapsto (u(t),v(t))$ be a closed embedding, where $u,v\in \kk[t]$ have degree $a>b\ge 1$ respectively. Let $\Gamma=\iota_{\p^2}(\nu(\A^1))$ $($where $\iota_{\p^2}$ is as in Definition~$\ref{UP2})$. Its closure $C=\overline{\Gamma}$ in $\p^2$ is an irreducible curve of degree $a$, and the  point $q=C \setminus \Gamma$ is $[0:1:0]$ and has multiplicity $m_q(C)=a-b$. Moreover, the line $\{x_0=0\}=\p^2\setminus U_{\p^2}$ is the tangent of $C$ at $q$. 
\end{lem}
\begin{proof}
Recall that $\iota_{\p^2}$ is the open embedding $(x,y)\mapsto [1:x:y]$. Hence, $\Gamma$ is the image of the morphism $\iota_{\p^2}\circ\nu\colon \A^1\to \p^2, t\mapsto [1:u(t):v(t)]$. We write $u=\sum_{i=0}^a u_i t^i$, $v=\sum_{i=0}^b v_i t^i$ and extend $\iota_{\p^2}\circ\nu$ to a morphism $\kappa\colon \p^1\to \p^2$, $[t_0:t_1]\mapsto [{t_0}^a:\sum_{i=0}^a u_i {t_0}^{a-i}{t_1}^i: \sum_{i=0}^b v_i{t_0}^{a-i}{t_1}^i]$. The point $q$ is the image of $[0:1]$ and is thus $[0:u_a:0]=[0:1:0]$. Calculating $\kappa([t:1])$ in the chart $x_1\not=0$, we obtain $t\mapsto (\frac{t^a}{\sum_{i=0}^a u_i {t}^{a-i}},\frac{\sum_{i=0}^bv_i {t}^{a-i}}{\sum_{i=0}^a u_i {t}^{a-i}})$, so $m_q(C)=a-b$, and the line $\{x_0=0\}=\p^2\setminus U_{\p^2}$ is the tangent of $C$ at $q$. 
\end{proof}
\begin{lem}\label{qinFn}
Let $\nu\colon \A^1\to \A^2, t\mapsto (u(t),v(t))$ be a closed embedding, where $u,v\in \kk[t]$ have degree $a>b\ge 1$ respectively, and that $b\nmid a$. Let $n\ge 1$ be an integer, let $X=\F_n$ and let $\Gamma=\iota_{\F_n}(\nu(\A^1))\subseteq X$, where $\iota_{\F_n}$ is as in Definition~$\ref{UFn}$. Then, the closure $C=\overline{\Gamma}$ is an irreducible closed curve of $X=\F_n$ that satisfies $C\cdot f_n=b$ and  $\Gamma=C\cap U_X$. Moreover, the point $q=C \setminus \Gamma$ and its multiplicity are given as follows:
\begin{enumerate}
    \item If $\frac{a}{b}>n$, then $q=[0:1;0:1]$, $C\cdot s_n=a-nb$ and $m_q(C)=\min(b,a-nb)$.
    \item If $\frac{a}{b}<n$, then $q=[1:0;0:1]$, $C\cdot s_n=0$ and $m_q(C)=\min(b,nb-a)$.
\end{enumerate}
\end{lem}
\begin{proof}
Recall that $\iota_{\F_n}$ is the open embedding $(x,y)\mapsto [1:x;1:y]$. Hence, $\Gamma$ is the image of the morphism $\iota_{\F_n}\circ\nu\colon \A^1\to \F_n, t\mapsto [1:u(t);1:v(t)]$. We write $u=\sum_{i=0}^a u_i t^i$, $v=\sum_{i=0}^b v_i t^i$ and extend $\iota_{\F_n}\circ\nu$ to a morphism $\kappa\colon \p^1\to \F_n$ given by
\[\begin{array}{llll}
\ [t_0:t_1]&\mapsto &[t_0^{a-nb}:\sum_{i=0}^a u_i {t_0}^{a-i}{t_1}^i; t_0^b: \sum_{i=0}^b v_i{t_0}^{b-i}{t_1}^i]& \text{ if }a> nb\text{ and by }\\
\ [t_0:t_1]&\mapsto& [1:t_0^{nb-a}\sum_{i=0}^a u_i {t_0}^{a-i}{t_1}^i; t_0^b: \sum_{i=0}^b v_i{t_0}^{b-i}{t_1}^i]& \text{ if }a< nb.\end{array}\]This implies that $C\cdot s_n=a-nb$ in the first case and $C\cdot s_n=0$ in the second.

The point $q=C\setminus \Gamma$ is the image of $[0:1]$ and is thus $[0:1;0:1]$ if $a>nb$ and $[1:0;0:1]$ if $a<nb$. To calculate the multiplicity at $q$, we write $\tilde{u}=\sum_{i=0}^a u_i {t}^{a-i}\in \kk[t]$, $\tilde{v}=\sum_{i=0}^bv_i {t}^{b-i}\in \kk[t]$, that satisfy $\tilde{u}(0)\tilde{v}(0)\not=0$. Therefore,
\[\begin{array}{rcl}
     \kappa([t:1])=[t^{a-nb}:\sum_{i=0}^a u_i {t}^{a-i}; t^b: \sum_{i=0}^bv_i {t}^{b-i}] =[t^{a-nb}:\tilde{u}(t); t^b: \tilde{v}(t)] = [\frac{t^{a-nb}\tilde{v}(t)^{n}}{\tilde{u}(t)}:1; \frac{t^b}{\tilde{v}(t)}:1 ]
\end{array}\] 
in a local chart.

If $a>nb$, we use the chart $\A^2\hookrightarrow \F_n, (x,y)\mapsto [x:1;y:1]$ and obtain the rational parametrisation $t\mapsto (\frac{t^{a-nb}\tilde{v}(t)^{n}}{\tilde{u}(t)},\frac{t^b}{\tilde{v}(t)})$, so $m_q(C)=\min(b,a-nb)$.

If $a<nb$ we use the chart $\A^2\hookrightarrow \F_n, (x,y)\mapsto [1:x;y:1]$ and obtain the rational parametrisation $t\mapsto (\frac{t^{nb-a}\tilde{u}(t)}{\tilde{v}(t)^{n}},\frac{t^b}{\tilde{v}(t)})$, so $m_q(C)=\min(b,nb-a)$.
\end{proof}
\begin{prop}\label{ExplicitMin}
Let $\nu\colon \A^1\to \A^2, t\mapsto (u(t),v(t))$ be a closed embedding, where $u,v\in \kk[t]$ have degree $a>b\ge 1$ respectively, and that $b\nmid a$. 
\begin{enumerate}
    \item\label{Emin1} If $\frac{a}{b}<\frac{3}{2}$, we define $C=\overline{\iota_{\p^2}(\nu(\A^1))}$ and obtain that $(C,\p^2)$ is a minimal Sarkisov pair of Sarkisov degree $(\frac{a}{3},M)$, where every element of $M$ is smaller than $\frac{a}{3}.$
    \item\label{Emin2} If $\frac{a}{b}\ge \frac{3}{2}$ and $n\ge 1$ is such that $\lvert \frac{a}{b}-n\rvert\le \frac{1}{2}$, we define $C=\overline{\iota_{\F_n}(\nu(\A^1))}$ and obtain that $(C,\mathbb{F}_n)$ is a minimal Sarkisov pair of Sarkisov degree $(\frac{b}{2},M)$, where every element of $M$ is smaller or equal to $\frac{b}{2}.$
\end{enumerate}
In both cases, no birational map $\varphi\colon \A^2\dasharrow \A^2$ sends $\nu(\A^1)$ onto a line of degree $1$. In particular, $\nu(\A^1)$ is a non-rectifiable line.
\end{prop}
\begin{proof} As $b\nmid a$, we have $b\ge 2$ and $a\ge 3$.

\ref{Emin1}: Suppose  that $\frac{a}{b}<\frac{3}{2}$, which implies that $b\ge 3$ and $a\ge 4$ and write $\Gamma=\iota_{\p^2}(\nu(\A^1))$, which is a curve isomorphic to $\A^1$. By Lemma~\ref{qinP2}, the closure $C=\overline{\Gamma}$ in $\p^2$ is an irreducible curve of degree $a$, and the point $q=C \setminus \Gamma$ is $[0:1:0]$ and has multiplicity $m=a-b$. As every other point of $C$ is smooth, the Sarkisov degree of $(C,\p^2)$ is thus $(\frac{a}{3},M)$, where every element of $M$ is smaller or equal to $m$. The inequality $\frac{a}{b}<\frac{3}{2}$ yields $m<\frac{a}{3}$. By Lemma~\ref{lem:Sarkisovdecrease}\ref{IneqTypeI}, the blow-up of $q$ gives a Sarkisov link that increases the Sarkisov degree, and the same holds by choosing any other point of $C$. As $\frac{a}{3}>1$, $(C,\p^2)$ satisfies the condition~\ref{Sarkisovminimal} of Proposition~\ref{Prop:Minimal}, so $(C,\p^2)$ is a minimal Sarkisov pair.

\ref{Emin2}: Suppose now that $\frac{a}{b}\ge \frac{3}{2}$ and choose $n\ge 1$ such that $\lvert \frac{a}{b}-n\rvert\le \frac{1}{2}$. We write  $\Gamma=\iota_{\F_n}(\nu(\A^1))\subseteq \F_n$. By Lemma~\ref{qinFn}, the closure $C=\overline{\Gamma}$ in $\F_n$ is an irreducible closed curve of $\F_n$ that satisfies $C\cdot f_n=b$. Moreover, the point $q=C \setminus \Gamma$ has multiplicity $\min(b,\lvert a-nb\rvert)=\lvert a-nb\rvert\le \frac{b}{2}$.  As every other point of $C$ is smooth, the Sarkisov degree of $(C,\F_n)$ is  $(\frac{b}{2},M)$, where every element of $M$ is at most $\frac{b}{2}$ (recall that $b\ge 2$). By Lemma~\ref{lem:Sarkisovdecrease}\ref{IneqTypeII}, performing a Sarkisov link of type \II at any point of $\F_n$ yields a curve of Sarkisov degree bigger or equal. It remains to consider the case of a link of type \III, in the case $n=1$. Here $\frac{a}{b}=\frac{3}{2}$, and $C\cdot s_1=a-b$ (Lemma~\ref{qinFn}). By Lemma~\ref{lem:Sarkisovdecrease}\ref{IneqTypeIII}, the link of type \III decreases the Sarkisov degree if and only if $C\cdot s_1<d=\frac{b}{2}$. But $a-b=C\cdot s_1=\frac{b}{2}$. We have proven that $(C,\F_n)$ satisfies the condition~\ref{Sarkisovminimal} of Proposition~\ref{Prop:Minimal} (note that $\frac{b}{2}\ge 1$ as $b\ge 2$), so $(C,\F_n)$ is a minimal Sarkisov pair.

In both cases, we have found a minimal pair of Sarkisov degree $(d,M)$ with $d\ge 1$ (as $b\nmid a$, we have $b\ge 2$ and $a\ge 3$). Hence, no birational map $\varphi\colon \A^2\dasharrow \A^2$ sends $\nu(\A^1)$ onto a line of degree $1$, as this one has Sarkisov degree $(\frac{1}{3},\varnothing)$. In particular, $\nu(\A^1)$ is a non-rectifiable line.
\end{proof}
\subsection{Affine lines in the plane of small degree} 
We now recall the main theorem of \cite{AM}.
\begin{thm} {\upshape \cite[Main theorem]{AM}}\label{ThmAM}
Let $L$ be a field of characteristic $p\ge 0$. Let $u,v\in L[x]$ be two polynomials of degree $m$ and $n$ respectively, such that $L[u,v]=L[x]$. Assume that $p$ does not divide $\gcd(m,n)$. Then, either $m$ divides $n$ or $n$ divides $m$.
\end{thm}
\begin{cor}\label{Cor:AM}Let  $L$ be any field and let $C\subset \A^2$ be a closed curve isomorphic to $\A^1$, of degree $a\ge 2$. If $\deg(f(C))\ge a$ for each $f\in \Aut(\A^2)$, then $\mathrm{char}(L)=p> 0$ and there exists $\varphi\in \GL_2(L)$ such that $\varphi(C)$ is the image of the closed embedding
\[\nu\colon \A^1\to \A^2, t\mapsto (u(t),v(t))\]
where $u,v\in L[t]$ have degree $a,b$ respectively, with $a>b\ge 2p$, $p\mid b, p\mid a$, $b\nmid a$. 
\end{cor}
\begin{proof}As $C$ is isomorphic to $\A^1$, it is the image of the closed embedding
\[\nu\colon \A^1\to \A^2, t\mapsto (u(t),v(t))\]
where $u,v\in L[t]$. Applying $(x,y)\mapsto (y,x)$, that is an element of $\GL_2(L)$, we may assume that $\deg(u)\ge \deg(v)$. If $\deg(u)=\deg(v)$, we apply an element $(x,y)\mapsto (x,y-\lambda x)$ for some $\lambda \in L$ and reduce to the case where $\deg(u)>\deg(v)$. This gives $\deg(u)=\deg(C)=a$. We then write $b=\deg(v)<a$. If $b$ divides $a$, then there exists $\mu\in L$ and $r\ge 1$ such that $\deg(u-\mu v^r)<\deg(u)=a$. Choosing $f=(x,y)\mapsto (x-\mu y^r,y)$ we obtain  $\deg(f(C))<a$, impossible by assumption. Hence, $b\nmid a$. If $b=0$, then $a=1$, contradicting the hypothesis. Also note that $a\nmid b$ as $a>b\ge 1$. This implies, by Theorem~\ref{ThmAM}, that $p\mid a$ and $p\mid b$. As $b\nmid a$, we then have $b\ge 2p$.
\end{proof}

We will prove the converse statement for Corollary~\ref{Cor:AM} in Corollary~\ref{Coro:NonRec} below. First, we prove Proposition~\ref{Prop:Mainprop} from the introduction.

\begin{proof}[Proof of Proposition~{\upshape \ref{Prop:Mainprop}}]We denote by $\kk$ an algebraic closure of $L$. We first show that if the result holds over $\kk$, it holds over $L$. Indeed, if the result holds over $\kk$, then we have  $\varphi(x,y)=(\alpha x +P(y), \beta y+\gamma)$ with $\alpha,\beta\in \kk^*,\gamma\in \kk, P(y)\in\kk[y]$. Now since $\varphi\in\Bir_L(\A^2)$, it follows that $\alpha,\beta\in L^*,\gamma\in L, P(y)\in L[y]$. We may thus assume that $L=\kk$.

As $a>b\ge 1$, we have $a\nmid b$, so Theorem~\ref{ThmAM} implies that $\mathrm{char}(\kk)=p>0$ and that $p$ divides $a$ and $b$. As $b\nmid a$, we have $b\ge 2p\ge 4$ and $a\ge 3p\ge 6$.

By Proposition~\ref{ExplicitMin}, no element of $\Bir_\kk(\A^2)$ sends $\Gamma$ onto a line of $\A^2$ of degree $1$. This implies that $(a^\prime,b^\prime)\not=(1,0)$, so $b^{\prime}\ge 1$.  As before, this yields $a^\prime\nmid b^\prime$ and thus $p$ divides $a^\prime$ and $b^\prime$ by Theorem~\ref{ThmAM}.

We may now apply Proposition~\ref{ExplicitMin} to both $\nu$ and $\nu'$ and construct two minimal Sarkisov pairs $(C,X)$ and $(C^{\prime},X^{\prime})$.

We first consider $\nu$ (the case of $\nu^{\prime}$ will be similar). If $\frac{a}{b}<\frac{3}{2}$, we choose $X=\p^2$. If $\frac{a}{b}\ge \frac{3}{2}$, we choose an integer $n\ge 1$ such that $\lvert \frac{a}{b}-n\rvert\le \frac{1}{2}$, and choose $X=\F_n$. In both cases, we choose $C=\overline{\iota_X(\Gamma)}$ and obtain a Sarkisov pair $(C,X)$ that is minimal by Proposition~\ref{ExplicitMin}.

We then apply the same reasoning to $\nu^{\prime}$ and find $X^{\prime}$, which is either $\p^2$ or $\F_n$ for some $n\ge 1$, with a minimal Sarkisov pair $(C^{\prime},X^{\prime})$, where $C^{\prime}=\overline{\iota_{X^{\prime}}(\Gamma^\prime)}$.

Identifying $\A^2$ with $U_X$ and $U_{X^{\prime}}$ respectively using $\iota_X$ and $\iota_{X^\prime}$, the birational map $\varphi$ can be seen as a birational map $\varphi\colon U_X\dasharrow U_{X^\prime}$ that restricts to a birational map $\Gamma\dasharrow \Gamma^{\prime}$. We therefore want to prove the following claim: the restriction of $\varphi$ is an isomorphism $U_X\iso U_{X^{\prime}}$, which corresponds to an automorphism of $\A^2$ of the form 
\[(x,y)\mapsto (\alpha x +P(y), \beta y+\gamma)\]
where $\alpha,\beta\in \kk^*$, $\gamma\in \kk$, $P\in \kk[y]$. This claim will imply that $t\mapsto (\alpha u(t) +P(v(t)), \beta v(t)+\gamma)$ is a closed embedding whose image is $\Gamma'$ and thus is equal to $\nu^\prime$, up to an automorphism of $\A^1$ at the source. Hence, $b^\prime=b$ and $a^\prime=\deg(\alpha u+P(v))$. As $b\nmid a$ and $b\nmid a^{\prime}$, we have $\deg(P(v))<\deg(\alpha u)=a$ and thus $\deg(P)<\frac{a}{b}$.

It remains to prove the claim. The extension of $\varphi$ gives a birational map of pairs $(C,X)\dasharrow (C^{\prime},X^{\prime})$, that we again denote by $\varphi$. We will apply Proposition~\ref{PropFlat}, which gives two cases, that we study below, as  {\bf (A)} and  {\bf (B)}. In each of the cases we study separately if $X=\p^2$ or $X=\F_n$.

{\bf (A)} Suppose first that $X=X^{\prime}$ and that $\varphi\in \Autz(X)$. 

{\bf (A1)} If $1<\frac{a}{b}< \frac{3}{2}$, then $X=\p^2$, $\deg(C)=a$, $C\setminus \Gamma=q=[0:1:0]$,  $m_q(C)=a-b$ and the line  $\{x_0=0\}=\p^2\setminus U_{\p^2}$ is the tangent of $C$ at $q$  (Lemma~\ref{qinP2}). As $\Gamma$ is isomorphic to $\A^1$, the curve $C$ is rational. Since $b\nmid a$ and $p \mid (a-b)$, $m_q(C)=a-b\ge p\ge 2$, so $q$ is singular, and is the unique singular point of $C$. Doing the same for $C^{\prime}$, we find that $\varphi$ is an automorphism of $\p^2$ that fixes $q=[0:1:0]$ and sends $\{x_0=0\}$ onto itself. It is thus of the form 
$[x_0:x_1:x_2]\mapsto [x_0:\alpha x_1 +\delta x_2+\epsilon x_0: \beta x_2+\gamma x_0]$
where $\alpha,\beta,\gamma,\delta,\epsilon \in \kk$, $\alpha\beta\not=0$. The restriction to $\A^2$, using $\iota_{\p^2}$, gives 
$(x,y)\mapsto (\alpha x +\delta y+\epsilon, \beta y+\gamma)$, which has the desired form.

{\bf (A2)} If $\frac{3}{2}\le \frac{a}{b}$, then $X=\F_n$, where $n\ge 1$ is such that $\lvert \frac{a}{b}-n\rvert\le \frac{1}{2}$. The point $q=C \setminus \Gamma$ is on the fibre $y_0=0$ and satisfies $m_q(C)=\lvert a-nb\rvert\le \frac{b}{2}$ (Lemma~\ref{qinFn}). As $p$ divides $a$ and $b$, we have $m_q(C)\ge p\ge 2$. Hence, $q$ is the unique singular point of $C$. Similarly, $q^\prime=C^\prime\setminus \Gamma^\prime$ is the unique singular point of $C^\prime$ and is also contained in the fibre $y_0=0$. Hence $\varphi(q)=q^\prime$ and $\varphi$  thus sends the fibre $y_0=0$ onto itself. The description of $\Aut(\F_n)$ (Example~\ref{Exa:GL2knFn}) implies that $\varphi$ is of the form
$[x_0:x_1;y_0:y_1]\mapsto [x_0:\alpha x_1+F(y_0,y_1)x_0; y_0:\beta  y_1+\gamma y_0]$
where $\alpha,\beta\in \kk^*$, $\gamma\in \kk$, $F\in \kk[y_0,y_1]_n$. The restriction to $\A^2$ gives $(x,y)\mapsto(\alpha x+F(1,y),\beta y+\gamma)$, which has the desired form.

{\bf (B)} Suppose now, as in Proposition~\ref{PropFlat}, that $\varphi$ can be decomposed as  $\varphi=\varphi_s \varphi_{s-1}\cdots \varphi_1,$ where $\varphi_i\colon (C_{i-1},X_{i-1})\dasharrow (C_i,X_i)$ is a Sarkisov link for each $i\in \{1,\ldots,s\}$, where $(C_0,X_0)=(C,X)$ and $(C_s,X_s)=(C^{\prime},X^{\prime})$, and where the Sarkisov degrees $(d_i,M_i)$ of $(C_i,X_i)$ satisfy $(d_0,M_0)= (d_1,M_1)= \cdots = (d_s,M_s).$ We prove the result by induction on $s$, the case $s=0$ corresponding to case {\bf (A)} above. The first link $\varphi_1\colon (C_0,X_0)\dasharrow (C_1,X_1)$ is between two Sarkisov pairs having the same degree. Lemma~\ref{lem:Sarkisovdecrease} describes the possibilities. In particular, we cannot have $X=\p^2$, as otherwise $C\subseteq X$ would be a cubic (Lemma~\ref{lem:Sarkisovdecrease}\ref{IneqTypeI}), impossible as $a\stackrel{\text{Lemma~\ref{qinP2}}}{=}\deg(C)\ge 6$. We then have $X=\F_n$ for some $n\ge 1$ with $\lvert \frac{a}{b}-n\rvert\le \frac{1}{2}$. Lemma~\ref{qinFn} implies that $d_0=\frac{b}{2}\geq 2$. The link $\varphi_1$ is not of type \III, as in that case $d_0=1$ (Lemma~\ref{lem:Sarkisovdecrease}\ref{IneqTypeIII}) and is not of type \IV, as in that case $n=0$.  Lemma~\ref{lem:Sarkisovdecrease}\ref{IneqTypeII} implies that $\varphi_1$ is a link of type \II centred at a point $u\in X$ with $m_u(C)=\frac{b}{2}\ge 2$. As $q$ is the unique possible singular point of $C$, $\varphi_1$ is centred at $q$ and $m_q(C)=\frac{b}{2}$. By Lemma~\ref{qinFn}, we have $m_q(C)=\lvert a-nb\rvert$, so $\lvert \frac{a}{b}-n\rvert=\frac{1}{2}$. We obtain two cases (again with Lemma~\ref{qinFn}):

{\bf (B1):}  $n=\frac{a}{b}-\frac{1}{2}$, $q=[0:1;0:1]$.

{\bf (B2):}  $n=\frac{a}{b}+\frac{1}{2}$, $q=[1:0;0:1]$. (Here $n\ge 2$).

In the first case, we may assume that $\varphi_1\colon \F_n\dasharrow \F_{n+1}$ is $[x_0:x_1;y_0:y_1]\mapsto  [x_0:x_1y_0;y_0:y_1]$, up to isomorphism at the target (Lemma~\ref{lem:FnFnplus1simple}). This replaces $\iota_{\F_n}$ with $\iota_{\F_{n+1}}$ and gives another minimal pair. The replacement corresponds to the identity on $\A^2$.

In the second case, we may assume that $\varphi_1\colon \F_n\dasharrow \F_{n-1}$ is $[x_0:x_1;y_0:y_1]\mapsto  [x_0y_0:x_1;y_0:y_1]$, up to isomorphism at the target (Lemma~\ref{lem:FnFnplus1simple}). This replaces $\iota_{\F_n}$ with $\iota_{\F_{n-1}}$ and gives another minimal pair. The replacement corresponds to the identity on $\A^2$.

These links do not do anything on $\A^2$, and the automorphisms of $\F_n$ correspond to the case {\bf (A2)}, that means triangular automorphisms of $\A^2$. This gives the result.
\end{proof}
\begin{cor}\label{Coro:NonRec}Let $L$ be any field. 
Let $\nu\colon \A^1\to \A^2, t\mapsto (u(t),v(t))$ be a closed embedding, with $u,v\in L[t]$,  $a=\deg(u)>\deg(v)=b\ge 1$ and $b\nmid a$, and let $\Gamma=\nu(\A^1)$.

If $D\subseteq \A^2$ is a line and $\varphi\colon \A^2\dasharrow \A^2$ is a birational map defined over $L$ that sends $\Gamma$ onto $D$, then $\deg(D)\ge a=\deg(\Gamma)$ and $\varphi\in \Aut(\A^2)$. In particular $\Gamma=\nu(\A^1)$ is a non-rectifiable line. 
\end{cor}
\begin{proof}Replacing $D$ by an equivalent curve of smaller degree, we may assume that $\deg(f(D))\ge \deg(D)$ for each $f\in \Aut(\A^2)$. By Proposition~\ref{ExplicitMin}, we have $\deg(f(D))\ge 2$. By Corollary~\ref{Cor:AM}, $\mathrm{char}(L)=p>0$ and we may replace $D$ with $\tau(D)$ where  $\tau\in \GL_2(L)$ and assume that $D$ is the image of the closed embedding $\nu^\prime\colon \A^1\to \A^2, t\mapsto (u^\prime(t),v^\prime(t))$
where $u^\prime(t),v^\prime(t)\in L[t]$ have degree $a^\prime,b^\prime$ respectively, with $a^\prime>b^\prime\ge 2p$, $p\mid b^\prime, p\mid a^\prime$, $b^\prime\nmid a^\prime$. Proposition~\ref{Prop:Mainprop} then gives $a=\deg(\Gamma)=\deg(D)$ and implies that $\varphi\in \mathrm{Aut}_L(\A^2)$.
\end{proof}
We are now able to prove Theorem~\ref{Mainthm}:

\begin{proof}[Proof of Theorem~{\upshape \ref{Mainthm}}]
Replacing $C$ by an equivalent curve of smaller degree, we may assume that $\deg(f(C))\ge \deg(C)$ for each $f\in \Aut(\A^2)$. By Corollary~\ref{Cor:AM}, $\mathrm{char}(L)=p>0$ and we may replace $C$ with $\tau(C)$ where  $\tau\in \GL_2(L)$ and assume that $C$ is the image of the closed embedding $\nu\colon \A^1\to \A^2, t\mapsto (u(t),v(t))$
where $u,v\in L[t]$ have degree $a,b$ respectively, with $a>b\ge 2p$, $p\mid b, p\mid a$, $b\nmid a$. 

We then do the same for $D$, replace it by an equivalent curve and obtain that it is the image of the closed embedding $\nu^\prime\colon \A^1\to \A^2, t\mapsto (u^\prime(t),v^\prime(t))$
where $u^\prime(t),v^\prime(t)\in L[t]$ have degree $a^\prime,b^\prime$ respectively, with $a^\prime>b^\prime\ge 2p$, $p\mid b^\prime, p\mid a^\prime$, $b^\prime\nmid a^\prime$. 

The fact that $\varphi\in \mathrm{Aut}_L(\A^2)$ now follows from Proposition~\ref{Prop:Mainprop}.
\end{proof}

\section{Examples of non-rectifiable lines}\label{Sec:Examples}
Most of the examples of non-rectifiable lines in $\A^2$ in the literature are given by the following classical procedure.
\begin{lem}\label{lem:Frobenius}Let $L$ be a field of characteristic $p>0$. For each integer $e\ge 1$, and each $s\in L[t]$, 
we have a closed embedding
\[\begin{array}{rccc}
& \A^1& \hookrightarrow& \A^2\\
\rho\colon & t & \mapsto & (t^{p^e}, t+s(t^p))
\end{array}\]
whose image is the irreducible curve defined by 
\[y^{p^e}=x+\tilde{s}(x^p),\]
where $\tilde{s}\in L[t]$ is obtained from $s$ by raising the coefficients to the power $p^e$: if $s=\sum_{i\ge 0} s_i t^i$ then $\tilde{s}=\sum_{i\ge 0} s_i^{p^e} t^i$.
\end{lem}
\begin{proof}
Let us denote by $u,v\in L[t]$ the polynomials $u=t^{p^e}$, $v=t+s(t^p)$. To prove that $\rho$ is a closed embedding, we need to show that $L[u,v]=L[t]$. To do this, we prove that $t^{p^i}\in L[u,v]$ for each $i\in \{0,\ldots,e\}$. The case $i=e$ follows from $u=t^{p^{e}}$. We then choose $i\in \{0,\ldots, e-1\}$, assume that $t^{p^{i+1}}\in L[u,v]$ and prove that $t^{p^i}\in L[u,v]$. We calculate
\[v^{p^i}=(t+s(t^p))^{p^i}=t^{p^i}+(s(t^p))^{p^i}.\]
As $(s(t^p))^{p^i}\in L[t^{p^{i+1}}]\subseteq L[u,v]$, we find that $t^{p^i}\in L[u,v]$.

We have now proven that $t^{p^i}\in L[u,v]$ for each $i\in \{0,\ldots,e\}$, so $t\in L[u,v]$, which proves that $\rho$ is a closed embedding.

Writing $s=\sum_{i\ge 0} s_i t^i$ with $s_i\in L$ for each $i$, we define $\tilde{s}=\sum_{i\ge 0} s_i^{p^e} t^i\in L[t]$. We then have 
\[v^{p^e}=t^{p^e}+(s(t^p))^{p^e}=u+(\sum_{i\ge 0} s_i t^{ip})^{p^e}=u+\sum_{i\ge 0} s_i^{p^e} t^{ip^{e+1}}=u+\tilde{s}(u^p).\]
This proves that the image of $\rho$ is contained in the curve given by $y^{p^e}=x+\tilde{s}(x^p)$. As the degree of this curve is $d=\max(p^e,p\deg(s))$, which is the degree of $\rho$, we find that the curve is irreducible and is the image of $\rho$.
\end{proof}

\begin{rem}
Each of the curves of Lemma~\ref{lem:Frobenius} gives a line in $\mathbb{A}^2$. Writing $r=\deg(s)$, if $rp\nmid {p^e}$ and ${p^e}\nmid rp$, we obtain a closed embedding of minimal degree, that is not rectifiable (Proposition~\ref{Prop:MinimalFrobenius}).  If $\deg(s(t^p))<p^e$ and $\deg(s(t^p))$ divides $p^e$, we may apply an automorphism to decrease the degree, and end up with examples that are not necessarily of the form as in Lemma~\ref{lem:Frobenius} (Proposition~\ref{newexample2}).
\end{rem}

\begin{prop}\label{Prop:MinimalFrobenius}
    Let $L$ be a field of characteristic $p>0$. Let $e,r\ge 2$ be integers such that $rp\nmid p^e$, $p^e\nmid rp$. For all $a_1,\ldots,a_r\in L$ with $a_r\not=0$,
we have a closed embedding
\[\begin{array}{rccc}
& \A^1& \hookrightarrow& \A^2\\
\rho\colon & t & \mapsto & (t^{p^e}, t+a_1t^p+a_2t^{2p}+\cdots +a_r t^{rp})
\end{array}\]
whose image is the irreducible curve $\Gamma\subseteq \A^2$ defined by 
\[y^{p^e}=x+a_1^{p^e}x^p+a_2^{p^e}x^{2p}+\cdots +a_r^{p^e} x^{rp}.\]
\begin{enumerate}
    \item\label{SegreNonrec} If $D\subseteq \A^2$ is a line and $\varphi\colon \A^2\dasharrow \A^2$ is a birational map defined over $L$ that sends $\Gamma$ onto $D$, then $\deg(D)\ge\deg(\Gamma)$ and $\varphi\in \Aut(\A^2)$. In particular $\Gamma=\rho(\A^1)$ is a non-rectifiable line.
    \item \label{Segrezero}
    If $L$ is algebraically closed and $p\nmid r$, we may reduce to the case $a_{r-1}=0$ by applying a translation.
    \item\label{SegreAut}
   Assume that $p\nmid r$, $rp <p^e$, $a_{r-1}=0$. Let $\lambda\in L$ and let $\Gamma^{\prime}\subseteq \A^2$ be the curve given by \[y^{p^e}=x+a_1^{p^e}x^p+a_2^{p^e}x^{2p}+\cdots +a_r^{p^e} x^{rp}+\lambda.\] Let $\varphi\in \Bir_L(\A^2)$ be such that $\varphi(\Gamma)=\Gamma^\prime$. Then, $\varphi\in \Aut(\A^2_L)$ is given by \[(x,y)\mapsto (\beta^{p^e} x,\beta y +\gamma),\] where $\beta\in L^*$, $\gamma\in L$, $\lambda=\gamma^{p^e}$ and $\beta^{ip-1}=1$ for each $i\in \{1,\ldots,r\}$ with $a_i\not=0$. In particular  \[\{\varphi\in \Bir_L(\A^2)\mid \varphi(\Gamma)=\Gamma'\}=\{\varphi\in \Aut_L(\A^2)\mid \varphi(\Gamma)=\Gamma'\}\]
   is finite and of cardinality at most $\gcd (ip-1 \,| a_i \neq 0)$.
\end{enumerate}
\end{prop}
\begin{proof}
    The fact that $\rho$ is a closed embedding and the equation of $\Gamma$ follow from Lemma~\ref{lem:Frobenius}. 
    
    Assertion \ref{SegreNonrec} follows from Corollary~\ref{Coro:NonRec}.

    \ref{Segrezero}: Let $f(x,y)=x+a_1^{p^e}x^p+a_2^{p^e}x^{2p}+\cdots +a_r^{p^e} x^{rp}-y^{p^e}\in L[x,y]$ be the equation of $\Gamma$.  If $L$ is algebraically closed and $p\nmid r$,  there exist $\mu, \tau \in L$ such that $f(x+\mu,y+\tau)=x+b_1^{p^e}x^p+b_2^{p^e}x^{2p}+\cdots +b_r^{p^e} x^{rp}-y^{p^e}$, where $b_1,\ldots,b_r\in L$ and $b_{r-1}=0$.
    This changes the parametrisation by a translation on $t$ and proves the assertion.
    
    \ref{SegreAut}: We denote by $L^\prime$ an extension of $L$ where $\mu\in L^{\prime}$ exists, such that $\lambda=\mu^{p^{e}}$. Then, the automorphism of $\A^2_{L^\prime}$ given by $(x,y)\mapsto (x,y+\mu)$ sends $\Gamma$ onto $\Gamma^\prime$. Hence, we have an isomorphism $\rho^\prime\colon \A^1\to \Gamma^\prime, t\mapsto (t^{p^e},t+a_1t^p+a_2t^{2p}+\cdots +a_r t^{rp}+\mu)$ that is defined over $L^\prime$. As $\varphi(\Gamma)=\Gamma'$, Proposition~\ref{Prop:Mainprop} implies that $\varphi\in \Aut(\A^2_{L^{\prime}})$ is of the form 
    \[(x,y)\mapsto (\alpha x+P(y), \beta y+\gamma)\]
    where $\alpha,\beta\in (L^{\prime})^*$, $\gamma\in L^{\prime}$, $P\in L^{\prime}[y]$ and $\deg(P)< \frac{p^e}{rp}$. Since $\varphi\in \Bir_L(\A^2)$, we find $\alpha,\beta\in L^*$, $\gamma\in L$, $P\in L[y]$. Moreover, there exists $\theta\in \Aut_{L^{\prime}}(\A^1)$ such that \[\varphi \circ \rho=\rho^{\prime}\circ \theta.\]
    Writing $\theta$ as $\theta(t)=\delta t+\epsilon$, where $\delta\in (L^{\prime})^*$ and $\epsilon\in L^{\prime}$, the equation $\varphi \circ \rho=\rho^{\prime}\circ \theta$ yields
    \[\begin{array}{rcl}
    \alpha t^{p^e}+P(t+a_1t^p+\cdots +a_r t^{rp})&=&(\delta t+\epsilon)^{p^e}\\
\beta (t+a_1t^p+\cdots +a_r t^{rp})+\gamma &=&(\delta t+\epsilon)+a_1(\delta t+\epsilon)^p+\cdots +a_r (\delta t+\epsilon)^{rp}+\mu\end{array}\]
As $\deg(P)< \frac{p^e}{rp}$, the coefficient of $t^{p^e}$ in the first equation yields $\alpha=\delta^{p^e}$ and $P=\epsilon^{p^e}\in L$. The coefficient of $t$ in the second equation gives  $\delta=\beta\in L^*$. The coefficient of $t^{rp}$ yields $\beta=\delta^{rp}$, so $\beta^{rp-1}=1$. As $p\nmid r$, $a_{r-1}=0$ and $(\delta t+\epsilon)^{rp}=(\delta^pt^p+\epsilon^p)^r=\delta^{pr}t^{pr}+r\delta^{(r-1)p}t^{(r-1)p}\epsilon^p+\cdots$, the coefficient of $t^{(r-1)p}$
yields $\epsilon=0$, so $P=0$. The second equation then gives $\beta=\delta$, $\mu=\gamma\in L$ and $\beta=\delta^{ip}=\beta^{ip}$ for each $i$ with $a_i\not=0$. {Thus $\beta^{ip-1}=1$, for each $i$ such that $a_i \neq 0$. Thus the assertion follows.}
\end{proof}

As explained before, almost all examples of non-rectifiable lines in the literature are as in Proposition~\ref{Prop:MinimalFrobenius}. We recollect them in Example~\ref{OldEx}. The only example that we found in the literature that is not of this form is due to Ganong, and given in Example~\ref{GanongNotFrob} below.

\begin{ex}\label{OldEx}
Let $L$ be a field of characteristic $p>0$. 

As explained in the introduction, in \cite{Se}, Segre gives the family of  non-rectifiable lines $t\mapsto (t^{p^2},t+t^{ pq})$, where $q\ge 2$ is an integer not divisible by $p$. The same example appears in \cite[Page 39]{Na}, and was cited in \cite[Page 268]{Moh} as ``Nagata's example''. This is a special case of Proposition~\ref{Prop:MinimalFrobenius}.

In \cite[page 653]{GanKod}, Ganong calls ``Segre lines'' those of the form $(y^q-x^p)^p+y=0$. After exchanging $x$ and $y$, these are special cases of Proposition~\ref{Prop:MinimalFrobenius}.  

In \cite[Page 2]{Sathaye}, the example of the line $y^{p^2}-x-x^{2p}$ is given (which is non-rectifiable if $p>2$). It is again a special case of Proposition~\ref{Prop:MinimalFrobenius}.
\end{ex}
\begin{ex}\label{GanongNotFrob}
Let $L$ be a field of characteristic $p>0$. Let $a,b\ge 2$ be integers not multiple of $p$. In \cite[Proposition 3.4]{Ganpencil}, Ganong gives the example of the curve $\Gamma\subseteq \A^2$ given by \[x=(y^p-x^b)^{ap}.\] 
We have an isomorphism 
\[
\A^1\to \Gamma, t \mapsto (t^{ap^2}, t+t^{abp}).
\]
whose inverse is $(x,y)\mapsto y-(y^p-x^b)^{ab}.$

In \cite[Proposition 3.4]{Ganpencil}, Ganong proves that no automorphism of $\A^2$ sends $\Gamma$ onto a translate (a curve given by $x=(y^p-x^b)^{ap}
+\lambda$ with $\lambda\in L^*$). This implies that $\Gamma$ is not equivalent to any of the lines of  Lemma~\ref{lem:Frobenius}, as these ones are equivalent to some of their translates (and to all of their translates over an algebraically closed field), by using a translation on $y$.
\end{ex}

In the next proposition, we construct examples of non-rectifiable lines with minimal degree which are given by $t \mapsto (u(t),v(t))$, where neither $u$ nor $v$ is a power of $t$, and show that these are not equivalent to the lines in Lemma~\ref{lem:Frobenius} and the lines given by Example~\ref{GanongNotFrob} (see Proposition \ref{Prop:NewList}\ref{NewListAut}).

\begin{prop}\label{Prop:NewList}
    Let $L$ be a field of characteristic $p>0$ and let $q\ge 2$ be an integer that is not a multiple of $p$. Let $w=\sum_{i=0}^r a_i t^{ip}\in L[t^p]\subseteq L[t]$ be a non-constant polynomial.
\begin{enumerate}
\item\label{NewListCloseEmb}
 We have a closed embedding
\[\begin{array}{rccc}
& \A^1& \hookrightarrow& \A^2\\
\rho\colon & t & \mapsto & (w(t)^{p^2}, t+w(t)+w(t)^{pq})
\end{array}\]
whose image is the curve $\Gamma\subseteq \A^2$, zero locus of the irreducible polynomial $f(y^{p^2}-x-x^{pq})-x$, where $f\in L[t^p]\subseteq L[t]$ is the polynomial $f=\sum_{i=0}^r a_i^{p^2} t^{ip}$.
    \item\label{NewListNonrec} If $D\subseteq \A^2$ is a line and $\varphi\colon \A^2\dasharrow \A^2$ is a birational map defined over $L$ that sends $\Gamma$ onto $D$, then $\deg(D)\ge\deg(\Gamma)$ and $\varphi\in \Aut(\A^2)$. In particular $\Gamma=\rho(\A^1)$ is a non-rectifiable line.
    \item\label{NewListAut}If $w=t^p+t^{p^2}+\sum_{i=3}^m a_i t^{p^i}$ for some $a_3,\ldots,a_m\in L$, the curve $\Gamma$ is not equivalent to a line as in Example~$\ref{GanongNotFrob}$ or as in Lemma ~$\ref{lem:Frobenius}$.
\end{enumerate}
\end{prop}
\begin{proof}\ref{NewListCloseEmb}:
 We  prove that $\rho$ is a closed embedding, by showing that the ring $R=L[a,b]\subseteq L[t]$ contains $t$, where $a=w^{p^2}$ and $b=t+w+w^{pq}$. We first observe that $c=b^{p^2}-a-a^{pq}\in R$ is equal to $t^{p^2}$. We then have $b^p=t^p+w^p+w^{p^2q}$, and as $w^p+w^{p^2q}\in L[t^{p^2}]=L[c]$, this gives $t^p\in R$. Finally, $b=t+w+w^{pq}$ with $w+w^{pq}\in L[t^p]\subseteq R$, so $t\in R$.

 To find the equation of the closed curve $\Gamma=\rho(\A^1)$, we recall that $w=\sum_{i=0}^r a_i t^{ip}$ and observe that $a=w^{p^2}=\sum_{i=0}^r a_i^{p^2}t^{ip^3} =\sum_{i=0}^r a_i^{p^2} c^{ip}=f(c)$. Hence, $\Gamma$ is contained in the zero locus of the polynomial $g=f(y^{p^2}-x-x^{pq})-x\in L[x,y]$. As $\deg(g)=\max(\deg_t w^{p^2}, \deg_t (t+w+w^{pq}))$, we find that $g$ is the equation of $\Gamma$ and is thus irreducible.

\ref{NewListNonrec}: As $w\not\in L$, we have $\deg(w)\ge p>1$. The degrees of the two components of $\rho$ are thus $\deg(w)p^2$ and $\deg(w)pq$. As both are at least $1$ and neither divides the other, we may apply Corollary~\ref{Coro:NonRec} (exchanging $x$ and $y$ if needed) and obtain \ref{NewListNonrec}.

 \ref{NewListAut}: We may assume that either $w=t^p+t^{p^2}$, in which case we set $m=2$ or $a_m\not=0$. In both cases,  $w=t^p+t^{p^2}+\sum_{i=3}^m a_i t^{p^i}$ and we have $\deg_t w=p^m$.
 
 We first prove that $\Gamma$ is not equivalent to a line as in Example~\ref{GanongNotFrob}.
   The degrees of the components of $\rho$ are $(p^{m+2},p^{m+1}q)$, so neither divides the other. The same holds for the pair of Example~\ref{GanongNotFrob}, that is $(ap^2,abp)$. By Proposition~ \ref{Prop:Mainprop}, if the curves are equivalent then $\{p^{m+2},p^{m+1}q\}=\{ap^2,abp\}$, which is not true since $p\nmid a$ and $p\nmid b$.
   
   We now prove that $\Gamma$ is not equivalent to an embedding as in Lemma~\ref{lem:Frobenius}. Assume for contradiction that we have an element $\varphi\in \Aut(\A^2)$ that sends $\Gamma^\prime$ onto $\Gamma$, where $\Gamma^{\prime}\subseteq \A^2$ is as in Lemma~\ref{lem:Frobenius}. The equation of $\Gamma^{\prime}$ is $y^{p^e}=x+\tilde{s}(x^p)$ where $e$ is a positive integer and $\tilde{s}=\sum_{i\ge 0} s_i^{p^e} t^i$. 

 Writing $\varphi(x,y)=(u(x,y),v(x,y))$, where $u,v\in L[x,y]$, the fact that $\varphi(\Gamma^\prime)=\Gamma$ yields
\begin{equation}\label{eqflambda}\tag{$\spadesuit$}f(v^{p^2}-u-u^{pq})-u=\lambda (y^{p^e}-x-\tilde{s}(x^p)),\end{equation}
for some $\lambda\in L^*$.
 Taking derivative of \eqref{eqflambda}  yields $\frac{\partial u}{\partial x}=\lambda $ and $\frac{\partial u}{\partial y}=0$. Hence, $u=\lambda x+M$, for some $M\in L[x^p,y^p]$. We consider two cases, depending on whether $M$ belongs to $L[x^p]$ or not.

{\bf A:} If $M\in L[x^p]$, then $M\in L$, as $u$ is a coordinate. We then obtain $v=\mu y+N$ for some $\mu\in L^*$ and $N\in L[x]$. So $v^{p^2}-u-u^{pq}\in \mu^{p^2}y^{p^2}+L[x]$. 
As $f(t)=t^p+t^{p^2}+\sum_{i=3}^m a_i^{p^2}t^{p^i}$, we find 
$f(v^{p^2}-u-u^{pq})-u\in f(\mu^{p^2}y^{p^2})+L[x]$, which contradicts Equation~\eqref{eqflambda}.

{\bf B:}  Assume now that $M\not\in L[x^p]$, which means that $d=\deg_y(M)\ge 1$, and thus $d=lp$ for some $l\ge 1$. As $u$ is a variable, it is almost monic in $y$: as a polynomial in $y$, the leading coefficient is an element of $L^*$. We can thus write  $u=\lambda x+\mu y^d+R$ where $R\in L[x^p,y^p]$ satisfies $\deg_y(R)<d$ and $\mu\in L^*$. We obtain 
\[u^{q}=(\lambda x +\mu y^d+R)^q\in q\lambda\mu^{q-1}x y^{d(q-1)}+xL[y]_{< d(q-1)} +L[y^p] +x^2L[x,y].\]
This gives
\[v^{p^2}-u-u^{pq}\in L^*x^py^{pd(q-1)}+x^pL[y]_{<dp(q-1)}-\lambda x +L[y^p]+x^{2p}L[x^p,y^p].\]
The coefficient of $x^{p^2}y^{p^2d(q-1)}$ of $(v^{p^2}-u-u^{pq})^p$ is then not zero. As $f(t)=t^p+t^{p^2}+\sum_{i=3}^m a_i^{p^2}t^{p^i}$, we find that  the coefficient of $x^{p^2}y^{p^2d(q-1)}$ of $f(v^{p^2}-u-u^{pq})-u$ is non-zero, contradicting \eqref{eqflambda}.

   Thus we proved that the embedding is not equivalent to any of the embeddings in Lemma~\ref{lem:Frobenius}.
\end{proof}

{We now recall the following classical conjecture.}

\smallskip
\noindent
\begin{conjecture} \label{ConjMoh}\cite[Conjecture 1]{Moh} (see also \cite[Conjectures 1 and 2]{Daigle1990} and \cite[Conjecture 4.15]{Ganpencil})
Let $L$ be an algebraically closed field of characteristic $p>0$. Every line in $\A^2_L$ is equivalent to a line $\Gamma$ that is the image of a closed embedding \[\rho\colon \A^1\to \A^2, t\mapsto (u(t),v(t))\]
where $u\in L[t^p]$.
   \end{conjecture}
This conjecture is still open. Proposition~\ref{newexample2} below shows that it is not possible to only consider embeddings of minimal degrees to prove it.
\begin{prop}\label{newexample2}Let $L$ be a field of characteristic $p>0$ and let $r,s\ge 2$ be integers such that $p\nmid r$ and $rp<p^s$. Choosing 
\[u=t^{p^{s-1}}+t^{p^sr}-(t+t^{pr}+t^{p^s})^r\quad \text{ and }\quad v= t+t^{pr}+t^{p^s},\]
we have a closed embedding
\[ \rho\colon  \A^1 \to \A^2, t \mapsto (u(t),v(t))\]
which satisfies $\deg(u)=r(p^s+p)-p^s$ and $\deg(v)=p^s$, so $\Gamma=\rho(\A^1)$ is of degree $r(p^s+p)-p^s$.

For each closed embedding 
\[ \rho^\prime\colon  \A^1 \to \A^2, t \mapsto (u^\prime(t),v^\prime(t))\]
    such that $\Gamma'=\rho^{\prime}(\A^1)$ is equivalent to $\Gamma$, we have $\deg(\Gamma^\prime)\ge \deg(\Gamma)$. Moreover, if equality holds, then $u^{\prime},v^{\prime}\not\in L[t^p]$.
\end{prop}
\begin{proof} By Lemma~\ref{lem:Frobenius}, we have a closed embedding 
    $\A^1 \to \A^2, t \mapsto (t^{p^{2s-1}}, t+t^{rp}+t^{p^s}).$ 
    As $p^s$ divides $p^{2s-1}$, we may decrease the degree by applying $(x,y)\mapsto (y^{p^{s-1}}-x,y)$ and obtain an equivalent embedding $t\mapsto (t^{p^{s-1}}+t^{rp^s}, t+t^{rp}+t^{p^s})$. We then apply $(x,y)\mapsto (x-y^r,y)$ and get the closed embedding $\rho\colon t\mapsto (u(t),v(t))$.

    As  $\deg(u)=r(p^s+p)-p^s>\deg(v)=p^s$ and $\gcd(r,p)=1$, we have $\deg(u)\nmid \deg(v)$ and $\deg(v)\nmid \deg(u)$, and $\deg(\Gamma)=\deg(u)=r(p^s+p)-p^s.$

    We now consider another  closed embedding $ \rho^\prime\colon  \A^1 \to \A^2, t \mapsto (u^\prime(t),v^\prime(t))$, such that $\Gamma^\prime=\rho^\prime(\A^1)$ is equivalent to $\Gamma$. By Corollary~\ref{Coro:NonRec}, we have $\deg(\Gamma')\ge \deg(\Gamma)$.

    Now let us assume that $\deg(\Gamma')=\deg(\Gamma)$. We show that $u^{\prime},v^{\prime}\not\in L[t^p]$. Exchanging $u^\prime$ and $v^\prime$ if needed, we may assume that $\deg(u^{\prime})\ge \deg(v^{\prime})$. We then choose $\xi\in L$ such that $v^{\prime\prime}=v^{\prime}-\xi u^{\prime}$ satisfies $\deg(u^\prime)>\deg(v^{\prime\prime})$. We then write $\Gamma^{\prime\prime}=\rho^{\prime\prime}(\A^1)$, where $\rho^{\prime\prime}(t)=(u^{\prime}(t),v^{\prime\prime}(t))$. We denote by $\varphi\in \Aut(\A^2)$ an automorphism sending $\Gamma$ onto $\Gamma^{\prime\prime}$. As $\Gamma^{\prime\prime}$ is not equivalent to a curve of smaller degree, we have $\deg(v'')\nmid \deg(u')$ and thus by Proposition~\ref{Prop:Mainprop}, we have $\varphi(x,y)=(\alpha x+P(y),\beta y+\gamma)$ for some $\alpha,\beta\in L^*, \gamma\in L, P\in L[y]$ and $\deg(P)<\frac{r(p^s+p)-p^s}{p^s}<r$. Let $\theta\in \Aut(\A^1)$ be such that $\varphi\circ \rho\circ \theta=\rho^{\prime\prime}$. Writing $\theta$ as $\theta(t)=\delta t+\epsilon$ with $\delta\in L^*$ and $\epsilon\in L$, the two coordinates of $\rho^{\prime\prime}$ are 
    \[ u^{\prime}(t)=\alpha u(\delta t+\epsilon)+P(v(\delta t +\epsilon))\text{ and }\quad v^{\prime\prime}(t)=\beta v(\delta t +\epsilon)+\gamma.\] 
    
    As $v=t+t^{pr}+t^{p^s}$, we get \[v^{\prime\prime}\in \beta\delta t+ L[t^p].\] 
    
    Writing $w=u+v^r=t^{p^{s-1}}+t^{p^sr}\in L[t^p]$ and $Q=P-\alpha y^r\in L[y]$, we obtain \[u^{\prime}(t)=\alpha w(\delta t+\epsilon)+Q(v(\delta t +\epsilon)).\] 
    
    We  have $\alpha w(\delta t+\epsilon)\in L[t^p]$ and $v(\delta t+\epsilon)\in \delta t+L[t^p]$. As $\deg P <r$ and $p\nmid r$, we have $\deg(Q)=r$, and $\frac{\partial u'(t)}{\partial t}=\delta \frac{\partial Q}{\partial y}(v(\delta t+\epsilon))$ is of degree $(r-1)p^s$. Therefore, $u'(t) \notin L[t^p]$. Since $v'=v''+\xi u'$, we have $\frac{\partial v'(t)}{\partial t}=\beta\delta+\xi \frac{\partial u'(t)}{\partial t}\not=0$, so $v'(t) \notin L[t^p]$.
\end{proof}

We now show how Proposition~\ref{Prop:Mainprop} implies the existence of moduli of arbitrarily large dimension of non-rectifiable lines not equivalent to each other. 
Furthermore, using these moduli we show existence of moduli of arbitrarily large dimension for $d$-dimensional affine varieties which are counterexamples
to the Zariski Cancellation Problem in positive characteristic. These varieties were called Asanuma threefolds in \cite{G}.

\begin{prop}\label{prop:family}
Let $k$ be a field of characteristic $p>0$
and fix an integer $d\geq 3$. The $d$-dimensional counterexamples
to the Zariski Cancellation Problem over $k$ admit moduli of
arbitrarily large dimension. The same holds for non-rectifiable
lines in $\A^2_k$ up to  automorphisms.

More precisely, for every integer $N\geq 1$ and $S=\A^N_k$, there exist
smooth affine morphisms
\[
 \pi_1\colon\GG\longrightarrow S,\qquad
 \pi_2\colon\mathcal Y\longrightarrow S
\]
of relative dimensions $d$ and $1$, respectively, such that
the following hold.
\begin{enumerate}
\item For every point $\mathfrak{p} \in S$, closed or not, the fibre $\mathcal Y_{\mathfrak{p}}\subset\A^2_{\kappa(\mathfrak{p})}$ of $\pi_2$ over $\mathfrak{p}$ is a non-rectifiable line and the fibre $\GG_{\mathfrak{p}}$ of $\pi_1$ over $\mathfrak{p}$ satisfies
\begin{equation}\label{pCancel}\tag{$\heartsuit$}
\GG_{\mathfrak{p}}\not\cong_{\kappa(\mathfrak{p})}\A^d_{\kappa(\mathfrak{p})},\qquad
 \GG_{\mathfrak{p}}\times_{\kappa(\mathfrak{p})}\A^1_{\kappa(\mathfrak{p})}\cong_{\kappa(\mathfrak{p})}\A^{d+1}_{\kappa(\mathfrak{p})}.
\end{equation}
\item For every field extension $K/k$ and all $\aaa,\bbb\in S(K)$,
\[
 \mathcal Y_{\aaa}\sim_K\mathcal Y_{\bbb}
 \Leftrightarrow
 \GG_{\aaa}\cong_K\GG_{\bbb}
 \Leftrightarrow \aaa=\bbb,
\]
where $\sim_K$ denotes equivalence under $\Aut_K(\A^2_K)$.
\end{enumerate}
\end{prop}

\begin{proof}
Let $m=d-2$ and  $r_1,\ldots,r_m$ be integers $\geq 2$.
 We denote by $R$ the polynomial ring in $N$ variables
$R=k[u_1,\ldots,u_N]$.

We choose integers $1<n_1<n_2<\cdots <n_N$ with $p\nmid n_i$ for each $i\in \{1,\ldots,N\}$. We then choose $s=p(p-1)n_N+1$ and $q=ps+1$. We then write 
\[
 F=-y^{p^2}+x+x^p
               +\sum_{i=1}^{N}u_i^{p^2}x^{pn_i}+x^{pq}\in R[x,y].
\]
We consider the families over $\Spec R=\A^N_k$ given by
\[
 \pi_1\colon\GG=\Spec\left(
 \frac{R[z_1,\ldots,z_m,w,x,y]}
      {(z_1^{r_1}\cdots z_m^{r_m}w+F)}
 \right) \to \Spec R=S
\]
and
\[
\pi_2\colon \mathcal{Y}=\Spec \left(\frac{R[x,y]}{F}\right) \to \Spec R=S.
\]

For each $\mathfrak{p} \in \Spec R=\A_k^N$, 
 the fibre $\mathcal{Y}_{\mathfrak{p}}$ of $\pi_2$ over $\mathfrak{p}$ is a non-rectifiable line in $\A_{\kappa(\mathfrak{p})}^2$ (by Proposition~\ref{Prop:MinimalFrobenius}) and thus
the fibre
$\GG_{\mathfrak{p}}$ of $\pi_1$ over $\mathfrak{p}$
satisfies \eqref{pCancel}, i.e.~is a
counterexample to the Zariski Cancellation Problem over $\kappa(\mathfrak{p})$
(\cite[Theorem A]{G}, \cite[Theorem B]{GG}).

Let $\aaa=(a_1,\ldots,a_N), \bbb=(b_1,\ldots,b_N) \in \A_k^N(K)$ be two elements.

If $\mathcal{Y}_{\aaa}$ and $\mathcal{Y}_{\bbb}$ are not equivalent to each other, then $\GG_{\aaa} \ncong \GG_{\bbb}$ by \cite[Theorem 4.11] {G} and \cite[Theorem~4.3]{GG}. It then remains to show that if there exists  $\theta\in \Aut_K(\A^2)$ such that  $\theta(\mathcal{Y}_{\aaa})=\mathcal{Y}_{\bbb}$ then $\aaa=\bbb$.

Proposition~\ref{Prop:MinimalFrobenius} gives isomorphisms $\A^1\iso \mathcal{Y}_{\aaa}$ and $\A^1\iso \mathcal{Y}_{\bbb}$  of degrees $(p^2,pq)$.  This implies, together with Proposition~\ref{Prop:Mainprop}, that $\theta=(x,y)\mapsto (\alpha x+\gamma,\beta y+P(x))$ for some $\alpha,\beta\in K^*$, $\gamma\in K$ and $P\in K[x]$.
Writing $F_\aaa= -y^{p^2}+x+x^p
               +\sum_{i=1}^{N}a_i^{p^2}x^{pn_i}+x^{pq}$ and $F_\bbb=-y^{p^2}+x+x^p
               +\sum_{i=1}^{N}b_i^{p^2}x^{pn_i}+x^{pq}$, there exists $\xi\in K^*$ such that \begin{equation}\label{Faaabbb}\tag{$\clubsuit$}F_\bbb(\alpha x+\gamma,\beta y+P(x))=\xi F_\aaa.\end{equation} 
               
              As $pq=p^2s+p$, we have \[(\alpha x +\gamma)^{pq}=(\alpha^{p^2}x^{p^2}+\gamma^{p^2})^{s}(\alpha^p x^p +\gamma^p).\]

Comparing the coefficient of $x^{p^2(s-1)+p}$ in \eqref{Faaabbb} yields
\[
 s\gamma^{p^2}\alpha^{p^2(s-1)+p}=0,
\] as
the polynomial $P(x)^{p^2}$ has only exponents divisible by $p^2$ and for $i\in \{1,\ldots,N\}$ we have $pn_i\le p(s-1)<p^2(s-1)+p$.
  Since $p\nmid s$ and $\alpha\ne0$, this forces $\gamma=0$.
  
As $\gamma=0$, the only exponents of $x$ divisible by $p^2$ in the left-hand side of  \eqref{Faaabbb} come from $P(x)^{p^2}$. As $p\nmid n_i$ for each $i$ and $p\nmid q$, this yields $P(x)^{p^2}=0$ and thus $P(x)=0$.

Equation \eqref{Faaabbb} now is $F_\bbb(\alpha x,\beta y)=\xi F_\aaa$, which yields
\[
 \beta^{p^2}=\xi=\alpha=\alpha^{p}=\alpha^{pq}.
\]
Hence, $\alpha^{p-1}=\alpha^{pq-1}=1$. As $pq-1=p^2s+p-1$ and $\gcd(s,p-1)=1$, we have $\gcd(p-1,pq-1)=1$. This implies that $\alpha=1$ and thus $\xi=\beta=1$. This gives $F_\bbb=F_\aaa$ and thus $\aaa=\bbb$.
 \end{proof}

\bibliography{refs}
\bibliographystyle{alpha}
\end{document}